\documentclass[11pt,reqno]{amsart}
\usepackage[T1]{fontenc}
\usepackage{lmodern}
\usepackage{amsmath,amssymb,mathtools,bm}
\usepackage{enumitem}
\usepackage{microtype}
\usepackage{geometry}
\usepackage{hyperref}
\hypersetup{colorlinks=true,linkcolor=red,citecolor=green,urlcolor=red}
\allowdisplaybreaks
\numberwithin{equation}{section}

\theoremstyle{plain}
\newtheorem{theorem}{Theorem}[section]
\newtheorem{proposition}[theorem]{Proposition}
\newtheorem{lemma}[theorem]{Lemma}
\newtheorem{corollary}[theorem]{Corollary}

\theoremstyle{definition}
\newtheorem{definition}[theorem]{Definition}
\newtheorem{assumption}[theorem]{Assumption}

\newcommand{\R}{\mathbb{R}}

\newcommand{\E}{\mathbb{E}}
\newcommand{\cL}{\mathcal{L}}
\newcommand{\cD}{\mathcal{D}}
\newcommand{\cE}{\mathcal{E}}

\newcommand{\cB}{\mathcal{B}}
\newcommand{\cG}{\mathcal{G}}

\DeclareMathOperator{\supp}{supp}
\DeclareMathOperator{\tr}{tr}

\newcommand{\1}{\mathbf{1}}
\newcommand{\dd}{\,\mathrm{d}}

\begin{document}

\author[X Feng]{Xuanrui Feng}
\address{School of Mathematical Sciences, Peking University, Beijing 100871, China.}
\email{pkufengxuanrui@stu.pku.edu.cn}

\author[Z Wang]{Zhenfu Wang}
\address{Beijing International Center for Mathematical Research, Peking University, Beijing 100871, China}
\email{zwang@bicmr.pku.edu.cn}

\title[Quantitative propagation of chaos for Landau--Coulomb]{Quantitative Kac's particle approximation for the Landau equation with Coulomb interactions}
\date{\today}

\begin{abstract}
    We prove quantitative propagation of chaos for Kac's conservative particle approximation of the three-dimensional spatially homogeneous Landau equation with Coulomb interactions. This is the first quantitative mean-field derivation of the Landau equation with Coulomb interactions from stochastic particle systems. We estimate the relative entropy of the joint law of Kac's system with respect to the tensorized Landau solution on any finite time interval. Combining this estimate with a relaxation-to-Maxwellian result, we also obtain uniform-in-time quantitative propagation of chaos.

    The main novelty is a new coercivity estimate for the relative entropy dissipation functional. On configurations whose empirical moments are close to those of the Landau solution, the dissipation functional controls a weighted projected Fisher information functional. This enables us to use the dissipation to control the singular correlation terms. For the large-velocity estimates, we also derive uniform-in-time logarithmic derivative estimates for the Landau equation using the Bernstein method.
\end{abstract}

\maketitle
\tableofcontents

\section{Introduction}\label{sec:introduction}

\subsection{Landau equation}\label{subsec:landau-equation}

The celebrated Landau equation in kinetic theory, introduced by Landau \cite{landau1936kinetische} in 1936, describes the evolution of the velocity distribution of particles in a plasma, where the charged particles interact through Coulomb forces. It arises formally as the grazing-collision limit of the famous Boltzmann equation introduced by Maxwell \cite{Maxwell1867} and Boltzmann \cite{boltzmann1872weitere}, which describes the dynamics of rarefied gases but barely fails to make sense in this Coulomb interaction regime.

We consider the spatially homogeneous Landau equation in $\R^3$ in the following form:
\begin{equation*}
    \partial_t f=q(f)=\int_{\R^3} Q(f,f)(v,w) \dd w,
\end{equation*}
where the quadratic Landau collision operator $Q(f,f)$ is defined by
\begin{equation}
    Q(f,f)(v,w)=(\nabla_v-\nabla_w) \cdot \left( a(v-w) \cdot (\nabla_v-\nabla_w) f(v)f(w) \right).
\end{equation}
Here the coefficient matrix $a$ is given by
\begin{equation}
    a(z)=|z|^{\gamma+2} \left( I-\frac{z}{|z|} \otimes \frac{z}{|z|} \right),
\end{equation}
where $\gamma \in [-3,1]$ represents the regularity of the interaction potential. The matrix $a(z)$ is positive semidefinite since it is a weighted projection, and it restricts the diffusion to the directions orthogonal to the velocity $z$. Using integration by parts and convolution notation, we write the Landau equation in divergence form
\begin{equation*}
    \partial_t f=\nabla \cdot \left( (a \ast f) \cdot \nabla f-(b \ast f) f \right),
\end{equation*}
where the coefficient vector is given by $b(z)=\nabla \cdot a(z)=-2 |z|^\gamma z$. An equivalent non-divergence form is given by
\begin{equation}\label{eq:landau-equation}
    \partial_t f=(a \ast f): \nabla^2 f- (c \ast f) f,
\end{equation}
where the coefficient scalar is given by
\begin{equation*}
    c(z)=
    \begin{cases}
        -2(\gamma+3) |z|^\gamma, \quad &\gamma \in (-3,1];\\
        -8\pi \delta_0, &\gamma=-3.
    \end{cases}
\end{equation*}
When $\gamma=-3$, the definition of $c$ is understood in the sense of distributions. We adopt the standard notation
\begin{equation*}
    \overline a=a \ast f, \quad \overline b=b \ast f, \quad \overline c=c \ast f.
\end{equation*}
One usually speaks of hard potentials if $\gamma \in (0,1]$, Maxwellian molecules if $\gamma=0$, moderately soft potentials if $\gamma \in [-2,0)$, and very soft potentials if $\gamma \in [-3,-2)$. In particular, the critical case $\gamma=-3$ corresponds to the real Coulomb interaction case, and thus is the most physically important case. Throughout this paper, we focus on the Coulomb case $\gamma=-3$.

The well-posedness of the spatially homogeneous Landau equation \eqref{eq:landau-equation} is now well-studied for all $\gamma$. We refer to Villani \cite{villani1998spatially} for Maxwellian molecules, Desvillettes--Villani \cite{desvillettes2000spatially1,desvillettes2000spatially2} for hard potentials, and Silvestre \cite{silvestre2017upper} for moderately soft potentials. The Coulomb interaction case, together with the regime of very soft potentials, requires more delicate estimates. Villani \cite{villani1998new} introduced a notion of $H$-solution based on the entropy dissipation functional, and Desvillettes \cite{desvillettes2015entropy} proved that $H$-solutions are weak solutions using a coercivity estimate of the entropy dissipation functional. The uniqueness of classical solutions was proved by Fournier \cite{fournier2010uniqueness}. The breakthrough paper of Guillen--Silvestre \cite{guillen2025landau2} proved the global well-posedness by showing that the Fisher information is monotone decreasing along the Landau equation. The global smooth solution conserves the total mass, momentum and kinetic energy
\begin{equation}\label{eq:conserve-quantities}
    \int f_t \dd v=\int f_0 \dd v, \quad \int vf_t \dd v=\int vf_0 \dd v, \quad \int |v|^2 f_t \dd v=\int |v|^2 f_0 \dd v
\end{equation}
and has monotone decreasing entropy and Fisher information
\begin{equation}\label{eq:monotone-decreasing}
    H(f_t)=\int f_t \log f_t \dd v \leq H(f_0), \quad I(f_t)=\int |\nabla \log f_t|^2 f_t \dd v \leq I(f_0).
\end{equation}

\subsection{Kac's program for the Landau equation}\label{subsec:kac-program}

A central task in kinetic theory is to rigorously derive the kinetic equations from certain microscopic particle systems by taking suitable limits. In 1956, Kac proposed his seminal program in \cite{kac1956foundations} for a rigorous mean-field derivation of spatially homogeneous kinetic equations from conservative stochastic particle systems. Kac also introduced the important notion of \textit{propagation of (molecular) chaos} to justify the asymptotic independence of the particles. Even when the initial velocities are independent and identically distributed, the particles become correlated at positive times due to binary collisions, but propagation of chaos indicates that as the particle number $N$ tends to infinity, any fixed number of given particles become asymptotically independent with a common law given by the limiting kinetic equation.

For the Boltzmann equation, Kac's program has been extensively developed. For Maxwellian molecules and hard potentials, see the works of McKean \cite{mckean1966speed}, Carlen--Carvalho--Le Roux--Loss--Villani \cite{carlen2010entropy}, Mischler--Mouhot \cite{mischler2013kac}, Hauray--Mischler \cite{hauray2014kac}, Carrapatoso \cite{carrapatoso2015quantitative} and Cortez--Fontbona \cite{cortez2018quantitative}. It was only recently that qualitative results were obtained by Fournier--Mischler \cite{fournier2025propagation} for moderately soft potentials and Tabary \cite{tabary2026propagation} for very soft potentials. Quantitative mean-field limit and propagation of chaos results still remain open in the regime of soft potentials.

For the Landau equation, Carrapatoso \cite{carrapatoso2016propagation} constructed the particle system and derived the associated Landau master equation for Maxwellian molecules by taking the grazing-collision limit of Kac's model for the Boltzmann equation. Denote by $V=(v_1, \cdots, v_N)$. The Landau master equation of Kac's particle system is given by
\begin{equation}\label{eq:landau-master-equation}
    \partial_t F_N=\cL_N F_N=\frac{1}{N} \sum_{i<j} (\nabla_{v_i}-\nabla_{v_j}) \cdot \left( a(v_i-v_j) \cdot (\nabla_{v_i}-\nabla_{v_j}) F_N \right).
\end{equation}
The initial value is chosen as fully tensorized $F_N(0)=f_0^{\otimes N}$ for simplicity, and thus $F_N(t)$ is a symmetric probability density function for any $t \geq 0$. We can also construct an explicit conservative stochastic particle system associated to the Landau master equation \eqref{eq:landau-master-equation}. Let $V_t^i \in \R^3$ be the velocity variable of particle $i$ at time $t$ with $1 \leq i \leq N$. Consider the evolution of the dynamics of large $N$ indistinguishable particles described by the following stochastic differential equation system:
\begin{equation}\label{eq:kac-system}
    \dd V_t^i=\frac{2}{N} \sum_{j \neq i} b(V_t^i-V_t^j) \dd t+\frac{\sqrt{2}}{\sqrt{N}} \sum_{j \neq i} \sigma(V_t^i-V_t^j) \dd Z_t^{i,j}, \quad i=1,2, \cdots, N.
\end{equation}
Here the coefficient matrix $\sigma(z)=a(z)^{1/2}$ is the square root of the positive semidefinite matrix $a(z)$. The random variable $Z_t^{i,j}$ is defined in the following antisymmetric sense. For all pairs $i<j$, we choose $\{Z_t^{i,j}\}$ as a family of $N(N-1)/2$ independent standard 3D Brownian motions, and we define $Z_t^{j,i}=-Z_t^{i,j}$. For the initial data, we choose $\{V_0^i\}$ independent with common law $f_0$. By It\^o's formula, it is straightforward to verify that the joint law of $\{V_t^i\}$ satisfies the Landau master equation \eqref{eq:landau-master-equation}. Moreover, we have the following pointwise conservation of momentum and kinetic energy for Kac's system \eqref{eq:kac-system}:
\begin{equation}\label{eq:pointwise-conservation}
    \sum_{i=1}^N V_t^i=\sum_{i=1}^N V_0^i, \quad \sum_{i=1}^N |V_t^i|^2=\sum_{i=1}^N |V_0^i|^2 \text{ a.s. }
\end{equation}
due to antisymmetry. The well-posedness of the Landau master equation \eqref{eq:landau-master-equation} was proved by Carrillo--Guo \cite{carrillo2025fisher} by showing that the Fisher information of $F_N(t)$ is monotone decreasing.

Kac's program for the Landau equation asks for a rigorous mean-field derivation from the Landau master equation \eqref{eq:landau-master-equation} or the particle system \eqref{eq:kac-system} to the Landau equation \eqref{eq:landau-equation} as $N \to \infty$. Denote by
\begin{equation*}
    F_{N,k}(t, v_1, \cdots, v_k)=\int_{\R^{3(N-k)}} F_N(t, v_1, \cdots, v_N) \dd v_{k+1} \cdots \dd v_N
\end{equation*}
the $k$-th order marginal density of $F_N$ for any fixed $1 \leq k \leq N$. Propagation of chaos requires us to establish the following mean-field limit:
\begin{equation*}
    F_{N,k}(t) \rightharpoonup f_t^{\otimes k}, \quad t \geq 0
\end{equation*}
as $N \to \infty$, which is equivalent to
\begin{equation*}
    \mu_N(t)=\frac{1}{N} \sum_{i=1}^N \delta_{V_t^i} \Rightarrow f_t, \quad t \geq 0
\end{equation*}
in probability as $N \to \infty$ by exchangeability and standard results in Sznitman \cite{sznitman1991topics}.

This mean-field convergence has been well studied for Maxwellian molecules in Carrapatoso \cite{carrapatoso2016propagation} and hard potentials in Fournier--Guillin \cite{fournier2017kac}. A quantitative uniform-in-time propagation of chaos in relative entropy was also recently obtained by Liu and the authors \cite{feng2026uniform} for Maxwellian molecules. Partial results on the Landau hierarchy for Coulomb interactions were obtained in Miot--Pulvirenti--Saffirio \cite{miot2011kac} and Carrillo--Guo \cite{carrillo2025fisher}. It was only recently that the authors proved a complete mean-field limit for the full range of potentials in \cite{feng2026kac}, including the most important case of Coulomb interactions, using the duality method of Bresch--Duerinckx--Jabin \cite{bresch2024duality}. The result also gives entropic chaos and strong convergence in $L^1$. A parallel work of Tabary \cite{tabary2025propagation} also resolved the cases of very soft potentials including Coulomb interactions, with a different tightness-uniqueness method. Both results are qualitative without an explicit convergence rate.

We also mention that there are other kinds of stochastic particle systems for approximating the Landau equation. For related results, we mention Fontbona--Gu\'erin--M\'el\'eard \cite{fontbona2009measurability}, Fournier \cite{fournier2009particle}, Fournier--Hauray \cite{fournier2016propagation} and Carrillo, Guo, Jabin and the authors \cite{carrillo2025relative}, which work on non-conservative Nanbu-type probabilistic models with $\gamma \in [-2,1]$; and also Du--Li \cite{du2024collision} and Du--Li--Xie--Yu \cite{du2025structure}, which work on structure-preserving collision-oriented particle systems using the random batch method.

\subsection{Main results}\label{subsec:main-results}

In this paper, we use the relative entropy method to derive a quantitative propagation of chaos estimate. An explicit vanishing-in-$N$ estimate of the normalized relative entropy between $F_N(t)$ and $f_t^{\otimes N}$ gives a convergence rate from $F_{N,k}(t)$ to $f_t^{\otimes k}$ in $L^1$ distance. For completeness, we make clear the definition of the normalized relative entropy as below.

\begin{definition}[Normalized relative entropy]\label{def:normalized-relative-entropy}
    For any two probability density functions $F_N$ and $G_N$ on $\R^{3N}$, the normalized relative entropy is defined as
    \begin{equation*}
        H_N(F_N|G_N)=\frac{1}{N} \int F_N \log \frac{F_N}{G_N} \dd V.
    \end{equation*}
\end{definition}

The relative entropy method for quantitative mean-field limits was introduced by Jabin and the second-named author in \cite{jabin2016mean,jabin2018quantitative} for first-order and second-order particle systems. In particular, this method is very powerful for the singular 2D vortex model \cite{feng2026quantitative1,feng2026quantitative2,guillin2024uniform,wang2025sharp}. For the Landau equation with Maxwellian molecules, the recent works \cite{carrillo2025relative,feng2026uniform} handle the Nanbu-type particle system and Kac's model respectively. We also mention Tabary \cite{tabary2025weak} for a weak-strong stability estimate for Coulomb interactions in relative entropy. In this paper, we show that the relative entropy method is also a right candidate for quantitative propagation of chaos for the Landau equation with Coulomb interactions.

We shall impose the following initial assumptions in this paper.

\begin{assumption}[Initial density]\label{ass:initial-density}
    Throughout this paper, we make the following assumptions on the initial value $f_0$.
    \begin{enumerate}
        \item Normalization: $f_0 \in L^1 \cap L^\infty(\R^3)$ with $f_0 \geq 0$ and
            \begin{equation*}
                \int f_0 \dd v=1, \quad \int v f_0 \dd v=0, \quad \int |v|^2 f_0 \dd v=3.
            \end{equation*}
        \item Entropy and Fisher information bounds:
            \begin{equation*}
                H(f_0)=\int f_0 \log f_0 \dd v=H_0<\infty, \quad I(f_0)=\int |\nabla \log f_0|^2 f_0 \dd v=I_0<\infty.
            \end{equation*}
        \item Gaussian upper bound and logarithmic derivative estimates:
            \begin{equation*}
                f_0(v) \leq L_0 e^{-|v|^2/L_0}, \quad |\nabla^k \log f_0(v)| \leq L_k \langle v \rangle^k, \quad k=1,2.
            \end{equation*}
    \end{enumerate}
\end{assumption}

The normalization conditions in (1) also hold for any $t \geq 0$ by the conservation laws of mass, momentum and kinetic energy of the Landau equation in \eqref{eq:conserve-quantities}. The entropy and Fisher information bounds in (2) also hold for any $t \geq 0$ with the same upper bounds since these two quantities are monotone decreasing along the Landau equation in \eqref{eq:monotone-decreasing}. Assumption (3) is more demanding and is often required for the relative entropy method for quantitative mean-field limits; see also \cite{carrillo2025relative,feng2026uniform} for related estimates. One of the key technical novelties of this paper is to prove that such estimates also hold for any $t \geq 0$ with appropriate bounds for the Landau equation with Coulomb interactions.

Our first main result is a quantitative relative entropy estimate between the Landau master equation \eqref{eq:landau-master-equation} and the Landau equation \eqref{eq:landau-equation} on any finite time interval.

\begin{theorem}[Finite-time relative entropy estimate]\label{thm:finite-time-relative-entropy}
    Under Assumption \ref{ass:initial-density}, let $f(t,v)$ be the unique global smooth solution of the Landau equation \eqref{eq:landau-equation} with initial value $f_0$. Let $F_N$ be the unique weak solution of the Landau master equation \eqref{eq:landau-master-equation} with initial value $f_0^{\otimes N}$. Then there exist a constant $C>0$ depending only on the initial bounds $H_0, I_0, L_0, L_1, L_2$, such that
    \begin{equation*}
        H_N(F_N(t)|f_t^{\otimes N}) \leq \frac{C}{N} \exp \left( Ct \sqrt{\log N} \right)
    \end{equation*}
    for any $t \geq 0$.
\end{theorem}

By the superadditivity of relative entropy and the Csisz\'ar--Kullback--Pinsker inequality, we deduce the following quantitative propagation of chaos and mean-field limit in $L^1$ distance.

\begin{corollary}[Quantitative propagation of chaos]\label{cor:quantitative-propagation-of-chaos}
    Under the same assumptions as Theorem \ref{thm:finite-time-relative-entropy}, we have quantitative propagation of chaos in $L^1$ distance:
    \begin{equation*}
        \|F_{N,k}(t)-f_t^{\otimes k}\|_{L^1} \leq \sqrt{4k H_N(F_N(t)|f_t^{\otimes N})} \leq C \sqrt{\frac{k}{N}} \exp \left( Ct \sqrt{\log N} \right)
    \end{equation*}
    for any $t \geq 0$ and any fixed $1 \leq k \leq N$.
\end{corollary}

Our next main result upgrades the previous results to uniform-in-time propagation of chaos.

\begin{theorem}[Uniform-in-time propagation of chaos]\label{thm:uniform-in-time-propagation-of-chaos}
    Under the same assumptions as Theorem \ref{thm:finite-time-relative-entropy}, there exist constants $c,C>0$ depending only on the initial bounds $H_0,I_0,L_0,L_1,L_2$, such that
    \begin{equation*}
        \sup_{t \geq 0} H_N(F_N(t)|f_t^{\otimes N}) \leq C \exp \left( -c(\log N)^{1/5} \right).
    \end{equation*}
    Consequently, for any fixed $1 \leq k \leq N$, we have
    \begin{equation*}
        \sup_{t \geq 0} \|F_{N,k}(t)-f_t^{\otimes k}\|_{L^1} \leq C \sqrt{k}\exp \left( -c(\log N)^{1/5} \right).
    \end{equation*}
\end{theorem}

One of the main technical novelties is the following uniform-in-time logarithmic derivative estimates.

\begin{proposition}[Uniform-in-time logarithmic derivative estimates]\label{prop:logarithmic-growth}
    Under Assumption \ref{ass:initial-density}, let $f(t,v)$ be the unique global smooth classical solution of the Landau equation \eqref{eq:landau-equation} with initial value $f_0$. Then there exist constants $c_0, C_0>0$ depending only on the initial bounds $H_0, I_0, L_0, L_1, L_2$, such that
    \begin{equation*}
        c_0 e^{-C_0|v|^2} \leq f(t,v) \leq C_0 e^{-c_0|v|^2}, \quad |\nabla^k \log f_t(v)| \leq C_0 \langle v \rangle^k, \quad k=1,2
    \end{equation*}
    for any $t \geq 0$ and any $v \in \R^3$.
\end{proposition}

Such logarithmic derivative estimates have been proved in \cite{carrillo2025relative} and generalized to any order in \cite{feng2026uniform} for Maxwellian molecules. The proofs strongly rely on the Maxwellian molecule nature, where the convolution coefficients in the Landau equation \eqref{eq:landau-equation} can be explicitly written out. This fails for the Coulomb interaction case.

\subsection{Outline of the proof}\label{subsec:proof-outline}

For the reader's convenience, in this subsection, we present a sketch of the proof of our main results.

The proof of Proposition \ref{prop:logarithmic-growth}, which will occupy Section \ref{sec:logarithmic-growth}, is based on technical computations on the global smooth solution of the Landau equation \eqref{eq:landau-equation} and quite separate from the rest of the proof concerning the particle system. The Gaussian bounds are estimated by the standard barrier function method with classical regularity estimates. For the logarithmic gradient estimate, we apply the Bernstein method as in \cite{carrillo2025relative,feng2026uniform} but with a different quotient auxiliary function
\begin{equation*}
    \Psi=\frac{|\nabla \log f|^2}{U-\log f},
\end{equation*}
where $U$ is a large positive constant. The quotient auxiliary function is motivated by Hamilton's gradient estimate for the heat equation \cite{hamilton1993matrix} and also used in Du--Li \cite{du2024collision} for Landau-type equations with regular kernels. We extend the relevant estimates to the Coulomb case, where the quotient structure is well adapted to the anisotropic regularity bounds of the coefficient matrix $\overline a$, and thus helps closing the Bernstein estimates. Then we build on the gradient estimate and play induction on $m$ with the auxiliary function
\begin{equation*}
     W_m=\langle v \rangle^{-2m} \frac{|\nabla^m f|^2}{f^2},
\end{equation*}
which implies higher order derivative estimates by the Bernstein method. In particular, we will show that the dissipation of $W_{m-1}$ is enough to control $W_m$.

For the relative entropy estimates, we need to overcome several intrinsic difficulties. The interaction has Coulomb singularity near $v=0$. The entropy dissipation has degeneracy in some fixed directions and has no uniform ellipticity bound when $v \to \infty$. The logarithmic derivative estimates also give polynomial growths at large velocities. Therefore, at different levels we perform various reductions to remove part of the difficulties, and finally we combine all the arguments together to close the estimate.

The first reduction removes a high-energy branch of the relative entropy and reduces the problem to the case where $F_N$ is supported in a low-energy region. We decompose as
\begin{equation*}
    F_N=p_N F_{N,+}+q_N F_{N,-}
\end{equation*}
according to the conserved energy of the configurations. The low-energy part $F_{N,+}$ and the high-energy part $F_{N,-}$ are supported in two different energy regions, and $p_N$ and $q_N$ are the associated masses. The initial Gaussian upper bound makes the mass and energy carried by the high-energy branch exponentially small in $N$. Comparing with the Maxwellian equilibrium and using the Gaussian bounds, the high-energy branch of the relative entropy is exponentially small. Therefore, it remains to estimate on the low-energy region $\cE_N \leq KN$. The standard relative entropy evolution formula is given by
\begin{equation*}
    \frac{\dd}{\dd t} H_N(F_N|f^{\otimes N})=-\cD_N(F_N|f^{\otimes N})+\int V_N F_N \dd V,
\end{equation*}
where $\cD_N$ is the entropy dissipation functional given by
\begin{equation*}
    \cD_N(F_N|f^{\otimes N})=\frac{1}{N^2} \sum_{i<j} \int a(v_i-v_j): \left( (\nabla_{v_i}-\nabla_{v_j}) \log \frac{F_N}{f^{\otimes N}} \right)^{\otimes 2} F_N \dd V,
\end{equation*}
and $V_N$ is a defect test function. The target defect estimate is to show
\begin{equation*}
    \int V_N F_N \dd V \leq \cD_N(F_N|f^{\otimes N})+C_0 R \left( H_N(F_N|f^{\otimes N})+\frac{1}{N} \right)+C_0 e^{-c_0R^2}
\end{equation*}
for any $R>0$, which is stated precisely in Proposition \ref{prop:defect-estimate}. Choosing $R^2 \sim \log N$ and applying Gr\"onwall's inequality will complete the proof.

To prove the defect estimate, we then apply a collision-flux rewriting to keep the structural properties of the defect functional. The second reduction removes the interactions for which at least one of the two velocities is larger than $R$, whose contribution is small because of the Gaussian tail estimates. This part creates the exponential in $R$ error term in the defect estimate.

For the small-velocity contribution, it is necessary to involve the entropy dissipation functional, but a direct Cauchy--Schwarz estimate would create an uncontrolled Fisher information term and lose the structure of the entropy dissipation functional. The dissipation is blind to certain directions and degenerates differently in different directions at large velocity. This requires us to split the configurations again according to their empirical moments. For the good configurations $\cG_N$, whose empirical moments are close to those of the macroscopic quantities averaged by $f$, we derive an explicit anisotropic coercivity estimate in Proposition \ref{prop:collision-coercivity}, which controls a projected version of the defect quantity. The remaining terms have no interactions and contain only fluctuations of one-particle observables, which are controlled by standard exponential concentration estimates.

The exceptional bad configurations $\cB_N$ have exponentially small mass under $f^{\otimes N}$. We propose a rare event estimate in Proposition \ref{prop:rare-event-entropy} to show $H_N(G_N|f^{\otimes N}) \geq c$ for any probability density $G_N$ supported in $\cB_N$. Therefore, a crude defect bound with an error of order $O(1)$ can be absorbed by the relative entropy. Finally, a partition estimate combines the two localized estimates together to close the proof.

For the uniform-in-time estimate in Theorem \ref{thm:uniform-in-time-propagation-of-chaos}, we use Theorem \ref{thm:finite-time-relative-entropy} up to time $s \sim \sqrt{\log N}$. The long-time estimates are transferred to the relative entropy with respect to the Maxwellian equilibrium, which is monotone decreasing in time and thus bounded by the estimate at time $s$. Interpolating these two estimates gives a uniform-in-time bound.

\subsection{Organization of the paper}\label{subsec:organization}

Throughout this paper, the constants $c,C$ and $c_0, C_0$ may change from line to line, which always are independent of $N$ and $t$ and depend only on the initial bounds $H_0, I_0, L_0, L_1, L_2$. The rest of this paper is organized as below. In Section \ref{sec:logarithmic-growth} we prove the technical estimates in Proposition \ref{prop:logarithmic-growth}, including the time-uniform Gaussian bounds and logarithmic derivative estimates. Section \ref{sec:entropy-evolution} starts the proof of the main results with localizing the energy and estimating the high-energy branch directly. For the low-energy branch, we compute its time evolution formula, which reduces Theorem \ref{thm:finite-time-relative-entropy} to a defect estimate in Proposition \ref{prop:defect-estimate}. Section \ref{sec:collision-flux} gives a collision-flux rewriting of the defect functional and applies a velocity truncation argument. Section \ref{sec:defect-estimates} closes the defect estimate by splitting the configurations and deriving two important estimates, namely a coercivity estimate for the entropy dissipation functional and a rare event estimate. This completes the finite-time result in Theorem \ref{thm:finite-time-relative-entropy}. Finally, in Section \ref{sec:uniform-in-time} we prove the uniform-in-time result in Theorem \ref{thm:uniform-in-time-propagation-of-chaos} by interpolating the finite-time estimate with a relaxation-to-equilibrium estimate.

\section{Logarithmic growth estimates}\label{sec:logarithmic-growth}

This section is devoted to the proof of Proposition \ref{prop:logarithmic-growth}.

\subsection{Gaussian bounds}\label{subsec:gaussian-bounds}

In this subsection, we prove the Gaussian upper bound and lower bound in Proposition \ref{prop:logarithmic-growth}. For the reader's convenience, we first gather some preliminary estimates concerning the coefficient matrix $\overline a$. These estimates are basically a combination of existing results in the literature.

\begin{lemma}[Preliminary estimates]\label{lem:preliminary-estimates}
    Under Assumption \ref{ass:initial-density}, let $f(t,v)$ be the unique global smooth solution of the Landau equation \eqref{eq:landau-equation} with initial value $f_0$. Then there exist constants $C>0$ and $C_k>0$ for any $k \geq 0$, depending only on the initial bounds $H_0, I_0, L_0$, such that
    \begin{enumerate}
        \item (uniform-in-time moment estimate)
            \begin{equation*}
                \sup_{t \geq 0} M_k(f_t) \leq C_k, \text{ where we denote by } M_k(f_t)=\int \langle v \rangle^k f_t \dd v;
            \end{equation*}
        \item (uniform-in-time $L^\infty$ bound)
            \begin{equation*}
                \sup_{t \geq 0} \|f_t\|_{L^\infty} \leq C;
            \end{equation*}
        \item (uniform-in-time coefficient upper bound)
            \begin{equation*}
                |\overline a| \leq C \langle v \rangle^{-1}, \quad |\nabla \overline a| \leq C \langle v \rangle^{-2};
            \end{equation*}
        \item (uniform-in-time anisotropic lower bound)
            \begin{equation*}
                \overline a \geq C^{-1} \left( \langle v \rangle^{-3} P+ \langle v \rangle^{-1} Q \right), \text{ where we denote by } P=\frac{v}{|v|} \otimes \frac{v}{|v|} \text{ and } Q=I-P.
            \end{equation*}
    \end{enumerate}
\end{lemma}

\begin{proof}
    For (1), by \cite[Lemma 8]{carrapatoso2017estimates}, we have $M_k(f_t) \leq C_k(1+t)$ for any $k \geq 0$ with $C_k$ depending only on $k$ and $L_0$. Also by \cite[Theorem 2]{carrapatoso2017estimates}, we have
    \begin{equation*}
        H(f_t|M) \leq C_\beta (1+t)^{-\beta},
    \end{equation*}
    for any $\beta>0$ with $C_\beta$ depending only on $\beta$ and $L_0$, where $M$ is the Gaussian density with the same mass, momentum and kinetic energy as $f_t$. By the Csisz\'ar--Kullback--Pinsker inequality and the Cauchy--Schwarz inequality, we write
    \begin{equation*}
        \int \langle v \rangle^k |f_t-M| \leq \|f_t-M\|_1^{1/2} \left( \int \langle v \rangle^{2k} |f_t-M| \right)^{1/2} \leq C_{k,\beta}(1+t)^{1/2-\beta/4} \leq C_{k,\beta}
    \end{equation*}
    for any $\beta \geq 2$. This proves (1) by choosing $\beta=2$, since $M$ has finite uniform-in-time moments. For (2) and (3), we refer to \cite[Remark 1.2 and Lemma 3.4]{feng2026kac} for related discussions. For (4), we refer to \cite[proof of Lemma 3.1]{silvestre2017upper}.
\end{proof}

Now we prove the Gaussian bounds. We will see from the proof below that it is not necessary to assume on the initial logarithmic derivative estimates in Assumption \ref{ass:initial-density} (3). A two-sided Gaussian bound assumption together with (1) and (2) would be enough. This is also valid for the preliminary estimates above.

\begin{proof}[Proof of Gaussian bounds]
    For the Gaussian upper bound, we apply \cite[Theorem 2.3]{guillen2025landau2}. On any finite time interval $[0,T]$, the Gaussian coefficients only depend on $L_0$ and the $L^\infty$ norm and a sufficiently high moment $M_k$ of $f_t$ for $0 \leq t \leq T$. By Lemma \ref{lem:preliminary-estimates} (1) and (2), the coefficients are uniform in time, and thus we have a uniform-in-time Gaussian upper bound.

    For the Gaussian lower bound, the logarithmic gradient estimate for $f_0$ gives an initial Gaussian lower bound
    \begin{equation*}
        f_0(v) \geq c_0 e^{-C_0|v|^2}
    \end{equation*}
    for some constants $c_0, C_0>0$ depending only on $L_1$. Now we need to propagate such lower bound. We first prove the Gaussian lower bound for $|v| \leq 1$, which is equivalent to a uniform-in-time positive lower bound. Define the auxiliary Gaussian function
    \begin{equation*}
        \phi(t,v)=c_0 e^{-C_0|v|^2-2CC_0t}.
    \end{equation*}
    Denote by $\cL=\overline a: \nabla^2-\overline c$. Using Lemma \ref{lem:preliminary-estimates} (3) and (4) and $\overline c \leq 0$, a direct computation shows
    \begin{equation*}
        (\partial_t-\cL) \phi=\phi \left( -2CC_0-4C_0^2 \overline a: v \otimes v+2C_0 \tr \overline a+\overline c \right) \leq 0.
    \end{equation*}
    Also we have $f_0(v) \geq \phi(0,v)$. Therefore, by maximum principle, we conclude by $f(t,v) \geq \phi(t,v)$ for any $t \geq 0$. This has proved the Gaussian lower bound on any finite time interval for any $|v| \leq 1$. The long-time estimate follows from \cite[Corollary 1.5]{golding2025global}, which shows
    \begin{equation*}
        \|f_t-M\|_{L^\infty} \leq Ce^{-\lambda t^s}
    \end{equation*}
    for some $\lambda,s,C>0$ depending only on $I_0$ and $L_0$. This completes the proof for $|v| \leq 1$. For $|v| \geq 1$, define the auxiliary Gaussian function $\psi(v)=d e^{-b|v|^2}$ with $d,b>0$ to be determined. Using Lemma \ref{lem:preliminary-estimates} (3) and (4), a direct computation shows
    \begin{equation*}
        (\partial_t-\cL) \psi=\psi \left( -4b^2 \overline a: v \otimes v+2b \tr \overline a+\overline c \right) \leq \psi (-4cb^2+2Cb) \langle v \rangle^{-1} \leq 0
    \end{equation*}
    for all $|v| \geq 1$ for any $b \geq C/(2c)+C_0$. Also we have $f_0(v) \geq \psi(v)$ for any $d \leq c_0$. On the boundary $|v|=1$, by previous discussions we also have $f(t,v) \geq \psi(v)$ for $d$ sufficiently small. Therefore, by maximum principle, we conclude by $f(t,v) \geq \psi(v)$ for any $t \geq 0$ for all $|v| \geq 1$. This completes the proof of the Gaussian lower bound.
\end{proof}

\subsection{Logarithmic gradient estimate}\label{subsec:logarithmic-gradient-estimate}

In this subsection, we prove the logarithmic gradient estimate in Proposition \ref{prop:logarithmic-growth}. The central idea is to apply the Bernstein method with a carefully designed auxiliary function. We first need to establish some anisotropic estimates for the coefficient matrix $\overline a$.

\begin{lemma}[Anisotropic estimates]\label{lem:anisotropic-estimates}
    Under Assumption \ref{ass:initial-density}, let $f(t,v)$ be the unique global smooth solution of the Landau equation \eqref{eq:landau-equation} with initial value $f_0$. Denote by $\partial_p=p \cdot \nabla$ for any fixed $p \in \R^3$. Then there exists a constant $C>0$ depending only on the initial bounds $H_0, I_0, L_0, L_1$, such that
    \begin{enumerate}
        \item (radial bounds)
            \begin{equation*}
                C^{-1} \langle v \rangle^{-3} \leq \overline a: P \leq C \langle v \rangle^{-3}, \quad |\partial_p \overline a:P| \leq C \langle v \rangle^{-3} |p|;
            \end{equation*}
        \item (anisotropic tensor bound)
            \begin{equation*}
                |\partial_p \overline a: p \otimes p| \leq C \frac{|p|}{|v|} \left( \langle v \rangle^{-1} |Q \cdot p|^2+\langle v \rangle^{-3} |P \cdot p|^2 \right),
            \end{equation*}
    \end{enumerate}
    where $P,Q$ are defined in Lemma \ref{lem:preliminary-estimates} (4).
\end{lemma}

The most important point here is that the different upper bounds in the radial direction and the tangential direction are consistent with the lower bounds of $\overline a$ in Lemma \ref{lem:preliminary-estimates} (4). This allows a good control of a cubic term in the form of $\partial_p \overline a: p \otimes p$ by the quadratic form $\overline a: p \otimes p$ in the Bernstein estimate below.

\begin{proof}
    Denote by $e=v/|v|$ for simplicity. For the first estimate in (1), the lower bound follows immediately from Lemma \ref{lem:preliminary-estimates} (4). For the upper bound, when $|v| \leq 1$ this also follows from Lemma \ref{lem:preliminary-estimates} (3). It suffices to prove for $|v| \geq 1$. Since $e \times v=0$, we have $e \times (v-w)=-e \times w$ and thus $|e \times (v-w)| \leq \min(|w|, |v-w|)$. Therefore, by the Gaussian upper bound, we have
    \begin{align*}
        \overline a: P=&\, \int \frac{|e \times (v-w)|^2}{|v-w|^3} f(w) \dd w\\
        \leq &\, \int_{|v-w| \geq |v|/2} \frac{|w|^2}{|v-w|^3} f(w) \dd w+\int_{|v-w| \leq |v|/2} \frac{f(w)}{|v-w|} \dd w\\
        \leq &\, C|v|^{-3}+C e^{-c|v|^2}.
    \end{align*}
    This gives the upper bound when $|v| \geq 1$. For the second estimate in (1), it still suffices to prove for $|v| \geq 1$. For any $q \in \R^3$, a direct computation shows
    \begin{equation*}
        \partial_p \overline a: q \otimes q=\int \left( 2\frac{(q \times (v-w)) \cdot (q \times p)}{|v-w|^3}-3 \frac{|q \times (v-w)|^2 (p \cdot (v-w))}{|v-w|^5} \right) f(w) \dd w.
    \end{equation*}
    Taking $q=e$ and using the previous bound, we have
    \begin{align*}
        |\partial_p \overline a :P| \leq &\, C|p| \left( \int_{|v-w| \geq |v|/2} \frac{|w|}{|v-w|^3} f(w) \dd w+ \int_{|v-w| \leq |v|/2} \frac{f(w)}{|v-w|^2} \dd w \right)\\
        \leq &\, C|p| \left( |v|^{-3}+e^{-c|v|^2} \right).
    \end{align*}
    This completes the proof of (1). For (2), taking $q=p$ makes the first term vanish.
    \begin{equation*}
        \partial_p \overline a: p \otimes p=-3\int \frac{|p \times (v-w)|^2 (p \cdot (v-w))}{|v-w|^5} f(w) \dd w.
    \end{equation*}
    It still suffices to prove for $|v| \geq 1$. We also divide the integration domain into two parts. The integral on $|v-w| \leq |v|/2$ has a Gaussian upper bound as previously, which satisfies the desired bound. For the far region, we decompose $p$ and apply the previous bound for $P \cdot p$ which is parallel to $e$.
    \begin{equation*}
        |p \times (v-w)| \leq |(Q \cdot p) \times (v-w)|+|(P \cdot p) \times (v-w)| \leq |Q \cdot p||v-w|+|P \cdot p||w|.
    \end{equation*}
    The remaining steps follow similarly as the proof of (1).
\end{proof}

Now we start to construct our Bernstein auxiliary function. The following lemma is the key Bernstein identity we need.

\begin{lemma}[Bernstein identity]\label{lem:bernstein-identity}
    Denote by $p=\nabla \log f$ and $H=\nabla^2 \log f$ for simplicity. Define the Bernstein auxiliary function
    \begin{equation*}
        \Psi=\frac{|\nabla \log f|^2}{U-\log f},
    \end{equation*}
    where $U$ is a sufficiently large constant such that $U-\log f \geq 1$. Define the differential operator
    \begin{equation*}
        \cL_p=\overline a:\nabla^2+2(\overline a \cdot p) \cdot \nabla.
    \end{equation*}
    Then we have the Bernstein identity
    \begin{align*}
        (\partial_t-\cL_p) \Psi+&\, \frac{2}{U-\log f} (\overline a \cdot p) \cdot \nabla \Psi\\
        =&\, \frac{1}{U-\log f} \left( -2 \tr( H \overline a H)+2 p \cdot \nabla \overline a:(H+p \otimes p)-2\nabla \overline c \cdot p-(\overline a:p \otimes p+\overline c) \Psi \right).
    \end{align*}
\end{lemma}

\begin{proof}
    For simplicity, we denote by $X=|p|^2$ and $Y=U-\log f$, and thus $\Psi=X/Y$. By the product rule and the chain rule, we have
    \begin{align*}
        \cL_p \left( \frac{X}{Y} \right)=&\, \frac{\cL_p X}{Y}-\frac{2}{Y^2} \overline a: (\nabla X \otimes \nabla Y+Xp \otimes \nabla Y)-\frac{X}{Y^2} \overline a: \nabla^2 Y+\frac{2X}{Y^3} \overline a: (\nabla Y)^{\otimes 2}\\
        =&\, \frac{\cL_p X}{Y}-\frac{X}{Y^2} \cL_p Y-\frac{2}{Y} \overline a: \nabla Y \otimes \nabla \left( \frac{X}{Y} \right).
    \end{align*}
    Since $\Psi=X/Y$ and $\nabla Y=-p$, we get
    \begin{equation*}
        (\partial_t-\cL_p) \Psi=\frac{1}{Y} (\partial_t-\cL_p) X-\frac{\Psi}{Y} (\partial_t-\cL_p) Y-\frac{2}{Y} (\overline a \cdot p) \cdot \nabla \Psi.
    \end{equation*}
    It suffices to compute the two terms $(\partial_t-\cL_p) X$ and $(\partial_t-\cL_p) Y$. We start with the explicit Landau equation
    \begin{equation*}
        \partial_t f=\overline a: \nabla^2 f-\overline c f.
    \end{equation*}
    Dividing both sides by $f$ gives
    \begin{equation*}
        \partial_t \log f=\overline a: \nabla^2 \log f+\overline a:(\nabla \log f)^{\otimes 2}-\overline c.
    \end{equation*}
    This exactly shows $(\partial_t-\cL_p) Y=\overline a: p \otimes p+\overline c$, giving the last term of the Bernstein identity. From the equation of $\log f$, we also get
    \begin{align*}
        \partial_t |\nabla \log f|^2=&\, 2 \partial_p \overline a: H+2\overline a: \nabla^2 p \cdot p+2 \partial_p \overline a: p \otimes p+4p \cdot \overline a \cdot \nabla p \cdot p-2\nabla \overline c \cdot p\\
        =&\, \overline a:\nabla^2 |p|^2-2 \tr (H \overline a H)+2 \overline a: p \otimes \nabla |p|^2+2 \partial_p \overline a: (H+p \otimes p)-2\nabla \overline c \cdot p.
    \end{align*}
    This shows that
    \begin{equation*}
        (\partial_t-\cL_p) X=-2\tr (H \overline a H)+2 \partial_p \overline a: (H+p \otimes p)-2\nabla \overline c \cdot p.
    \end{equation*}
    Substituting the two terms into the formula of $\Psi$ gives the desired identity.
\end{proof}

The next step is to estimate the remainder term in the Bernstein identity.

\begin{lemma}[Bernstein differential inequality]\label{lem:bernstein-differential-inequality}
    There exists a positive constant $C$ depending only on the initial bounds $H_0, I_0, L_0, L_1$, such that
    \begin{equation*}
        (\partial_t-\cL_p) \Psi+ \frac{2}{Y} (\overline a \cdot p) \cdot \nabla \Psi \leq \frac{\cD_p}{Y} \left( C+C \sqrt{\Psi}-\Psi \right),
    \end{equation*}
    where we denote by $\cD_p=\overline a: \nabla \log f \otimes \nabla \log f \geq 0$ and recall $Y=U-\log f$.
\end{lemma}

\begin{proof}
    We start with the Bernstein identity in Lemma \ref{lem:bernstein-identity} at any fixed $(t,v)$. By Lemma \ref{lem:preliminary-estimates} (4), the trace term in the dissipation terms is bounded below by
    \begin{equation*}
        \tr (H \overline a H) \geq C^{-1} \left( \langle v \rangle^{-1} \|H-PHP\|_2^2+\langle v \rangle^{-3} \|PHP\|_2^2 \right),
    \end{equation*}
    where $\|\cdot\|_2$ denotes the Frobenius norm of a matrix. By the Cauchy--Schwarz inequality and Lemma \ref{lem:anisotropic-estimates} (1), we write
    \begin{align*}
        |\nabla \overline a:H| \leq &\, |P \nabla \overline a P||PHP| +|\nabla \overline a-P \nabla \overline a P||H-PHP|\\
        \leq &\, \left( \langle v \rangle^{-1} \|H-PHP\|_2^2+\langle v \rangle^{-3} \|PHP\|_2^2 \right)^{1/2} \left( \langle v \rangle \|\nabla \overline a\|_2^2+\langle v \rangle^3 \|P \nabla \overline a P\|_2^2 \right)^{1/2}\\
        \leq &\, C \langle v \rangle^{-3/2} \left( \tr (H \overline a H) \right)^{1/2}.
    \end{align*}
    Using again the Cauchy--Schwarz inequality, we have a first bound of two terms in the Bernstein identity
    \begin{equation*}
        -2\tr (H \overline a H)+2 \partial_p \overline a: H \leq C \langle v \rangle^{-3} |p|^2 \leq C \cD_p,
    \end{equation*}
    where we have used the ellipticity estimate in Lemma \ref{lem:preliminary-estimates} (4). The remaining terms are estimated directly. By Lemma \ref{lem:anisotropic-estimates} (2) and Lemma \ref{lem:preliminary-estimates} (4), the cubic term is bounded by
    \begin{equation*}
        2 \partial_p \overline a: p \otimes p \leq C|p| \langle v \rangle^{-1} \cD_p \leq C \sqrt{\Psi} \cD_p
    \end{equation*}
    using the Gaussian lower bound of $f$. The terms involving $\overline c$ are bounded by
    \begin{equation*}
        -2 \nabla \overline c \cdot p-\overline c \Psi \leq C f \langle v \rangle^3 \cD_p \leq C \cD_p
    \end{equation*}
    using the Gaussian upper bound and lower bound of $f$. A simple bookkeeping gives the desired inequality.
\end{proof}

With this differential inequality, we have the following localized maximum principle.

\begin{proposition}[Localized maximum principle]\label{prop:localized-maximum-principle}
    Let $\chi(t,v)$ be any nonnegative compactly supported smooth truncation function. Then we have
    \begin{equation*}
        \sup_{[0,T] \times \R^3} \chi \Psi \leq \max \left( \sup_{\R^3} (\chi \Psi)(0,v), C \|\chi\|_{L^\infty}, C \sup_{\chi>0} \langle v \rangle^3 \cE[\chi] \right)
    \end{equation*}
    for some constant $C$ depending only on the initial bounds $H_0, I_0, L_0, L_1$, where
    \begin{equation*}
        \cE[\chi]=(\partial_t \chi)_+ +|\overline a: \nabla^2 \chi|+(2+4Y) \overline a: (\nabla \chi)^{\otimes 2} \chi^{-1}.
    \end{equation*}
\end{proposition}

\begin{proof}
    Let $(t_0, v_0)$ be the maximal point of $\chi \Psi$ in $[0,T] \times \R^3$. If $t_0=0$ or $\chi(t_0,v_0)=0$ or $\Psi(t_0, v_0) \leq 4C^2+4C$ with $C$ the constant in Lemma \ref{lem:bernstein-differential-inequality}, then obviously we have completed the proof. Therefore, it suffices to prove on the remaining case. At this maximal point, we have
    \begin{equation*}
        (\partial_t-\cL_p) (\chi \Psi)+\frac{2}{Y} (\overline a \cdot p) \cdot \nabla (\chi \Psi) \geq 0.
    \end{equation*}
    By the product rule and Lemma \ref{lem:bernstein-differential-inequality}, the left-hand side is bounded by
    \begin{equation*}
        \frac{\chi \cD_p}{Y} \left( C+C\sqrt{\Psi}-\Psi \right)+\Psi \left( (\partial_t-\cL_p) \chi+\frac{2}{Y} (\overline a \cdot p) \cdot \nabla \chi \right)-2\overline a :\nabla \chi \otimes \nabla \Psi,
    \end{equation*}
    which is thus nonnegative at $(t_0,v_0)$. Since $\Psi(t_0,v_0) \geq 4C^2+4C$ by assumption, the first term is bounded by $-\chi \cD_p \Psi/(2Y)$. For the last term, since $\nabla (\chi \Psi)(t_0,v_0)=0$, we have $\nabla \Psi=-\Psi \nabla \chi/\chi$. Therefore, using $Y \geq 1$, we have
    \begin{equation*}
        \frac{\chi \cD_p}{2Y} \Psi \leq \Psi \left( (\partial_t \chi)_+ +|\overline a: \nabla^2 \chi|+2|(\overline a \cdot p) \cdot \nabla \chi|+2\chi^{-1} \overline a: \nabla \chi \otimes \nabla \chi \right).
    \end{equation*}
    Since $\Psi(t_0,v_0)>0$, we divide both sides by $\Psi$ and apply the Cauchy--Schwarz inequality to the absolute value term.
    \begin{equation*}
        \frac{\chi \cD_p}{4Y} \leq (\partial_t \chi)_+ +|\overline a: \nabla^2 \chi|+(2+4Y) \overline a: (\nabla \chi)^{\otimes 2} \chi^{-1}.
    \end{equation*}
    By Lemma \ref{lem:preliminary-estimates}, we have
    \begin{equation*}
        \cD_p \geq C^{-1} \langle v \rangle^{-3} |p|^2=C^{-1} \langle v \rangle^{-3} Y \Psi.
    \end{equation*}
    Substituting this lower bound into the previous estimate gives the desired result.
\end{proof}

With this localized maximum principle, we are finally ready at proving the logarithmic gradient estimate in Proposition \ref{prop:logarithmic-growth}.

\begin{proof}[Proof of logarithmic gradient estimate]
    We fix a smooth function $\xi: [0,\infty) \to [0,1]$ such that
    \begin{equation*}
        \xi|_{[0,1/2]} \equiv 1, \quad \xi|_{[1,\infty)} \equiv 0, \quad \|\xi'\|_{L^\infty} \leq C.
    \end{equation*}
    For any $R \geq 1$, we define the rescaled truncation function $\xi_R(v)=\xi(|v|/R)$, which is radial and equal to $1$ on $B_{R/2}$ and supported in $\overline B_R$, and satisfies
    \begin{equation*}
        |\nabla \xi_R| \leq C R^{-1} \leq C \langle v \rangle^{-1}, \quad |\nabla^2 \xi_R| \leq C R^{-2} \leq C \langle v \rangle^{-2}.
    \end{equation*}
    We apply Proposition \ref{prop:localized-maximum-principle} to $\chi=|\xi_R|^2$. The initial quantity is bounded by Assumption \ref{ass:initial-density}.
    \begin{equation*}
        \Psi(0,v)=\frac{|\nabla \log f_0|^2}{U-\log f_0} \leq \frac{L_1^2}{c_0} \leq C.
    \end{equation*}
    The $L^\infty$ norm of $\chi$ is trivially bounded by $1$. It remains to compute $\cE[\chi]$. The time derivative vanishes since $\chi$ is independent of $t$. The quadratic term is bounded by Lemma \ref{lem:preliminary-estimates}.
    \begin{equation*}
        |\overline a: \nabla^2 \chi| \leq C \langle v \rangle^{-3}.
    \end{equation*}
    The last term is bounded by Lemma \ref{lem:anisotropic-estimates} and the Gaussian bounds, since $\xi_R$ is radial.
    \begin{equation*}
        (2+4Y) \overline a: (\nabla \chi)^{\otimes 2} \chi^{-1} \leq C \langle v \rangle^2 |\nabla \xi_R|^2 \overline a: e \otimes e \leq C \langle v \rangle^{-3}.
    \end{equation*}
    In conclusion, we get $\xi_R^2 \Psi \leq C$ by Proposition \ref{prop:localized-maximum-principle}. For any fixed $v$, choose $R=2\langle v \rangle$ and we have $\Psi(t,v) \leq C$. Using the Gaussian lower bound, we conclude by
    \begin{equation*}
        |\nabla \log f(t,v)|^2 \leq \Psi(t,v) (U-\log f(t,v)) \leq C \langle v \rangle^2.
    \end{equation*}
    This completes the proof.
\end{proof}

\subsection{Logarithmic Hessian estimate}\label{subsec:logarithmic-hessian-estimate}

In this subsection, we finish the proof of the last part of Proposition \ref{prop:logarithmic-growth}, say the logarithmic Hessian estimate. Indeed, we prove a stronger result of higher order in the following proposition. Choosing $m=2$ would recover the Hessian estimate.

\begin{proposition}[Higher order logarithmic estimates]\label{prop:higher-order-logarithmic-estimates}
    Under Assumption \ref{ass:initial-density} with the logarithmic derivative estimates in (3) valid for $k=1, \cdots, m$, let $f(t,v)$ be the unique global smooth classical solution of the Landau equation \eqref{eq:landau-equation} with initial value $f_0$. Then there exist a constant $C_0>0$ depending only on the initial bounds $H_0, I_0, L_0, L_1, \cdots, L_m$, such that
    \begin{equation*}
        |\nabla^k \log f_t(v)| \leq C_0 \langle v \rangle^k, \quad k=1, \cdots, m
    \end{equation*}
    for any $t \geq 0$ and any $v \in \R^3$.
\end{proposition}

This result extends the logarithmic estimates of higher order for Maxwellian molecules in \cite{feng2026uniform} to Coulomb interactions. The basic idea is similar, based on an inductive Bernstein estimate given the logarithmic gradient estimate.

We play induction on $m$. The case $m=1$ has been proved in the previous subsection. Assume now that $|\nabla^k \log f_t(v)| \leq C_0 \langle v \rangle^k$ for any $1 \leq k \leq m-1$ with $m \geq 2$. We start with a higher order derivative estimate of $\overline a$.

\begin{lemma}[Higher order derivative estimate]\label{lem:higher-order-derivative-estimate}
    Under the assumptions of Proposition \ref{prop:higher-order-logarithmic-estimates}, there exists a constant $C>0$ depending only on the initial bounds $H_0, I_0, L_0, L_1, \cdots, L_m$, such that
    \begin{equation*}
        |\nabla^k \overline a| \leq C \langle v \rangle^{-k-1}
    \end{equation*}
    for any $1 \leq k \leq m$.
\end{lemma}

\begin{proof}
    The case $k=1$ follows from Lemma \ref{lem:preliminary-estimates} (3). For $k \geq 2$, we start with the following explicit formula with any multi-index $(j_1, \cdots, j_k)$.
    \begin{equation*}
        \partial_{j_1 \cdots j_k} \overline a=\int \partial_{j_1} a(v-w) \partial_{j_2 \cdots j_k} f(w) \dd w.
    \end{equation*}
    By the induction hypothesis and the Gaussian upper bound and the Fa\`a di Bruno formula, we have
    \begin{equation*}
        |\nabla^k f| \leq C_0 \langle v \rangle^k f \leq C_0 \langle v \rangle^k e^{-c_0|v|^2}
    \end{equation*}
    for any $1 \leq k \leq m-1$. Therefore, when $|v| \leq 1$, we have
    \begin{align*}
        |\partial_{j_1 \cdots j_k} \overline a| \leq &\, C_0 \int |v-w|^{-2} \langle w \rangle^{k-1} e^{-c_0|w|^2} \dd w\\
        \leq &\, C \int_{|v-w| \leq 1} |v-w|^{-2} \dd w+C \int_{|v-w| \geq 1} \langle w \rangle^{k-1} e^{-c_0 |w|^2} \dd w\\
        \leq &\, C \leq C \langle v \rangle^{-k-1}.
    \end{align*}
    It suffices to prove for $|v| \geq 1$. We split the integration domain into two parts $|w| \leq |v|/2$ and $|w| \geq |v|/2$ as before. For $|w| \leq |v|/2$, we integrate by parts to get
    \begin{align*}
        \left| \int_{|w| \leq |v|/2} \partial_{j_1} a(v-w) \partial_{j_2 \cdots j_k} f(w) \dd w \right| &\, \leq \left| \int_{|w| \leq |v|/2} \partial_{j_1 \cdots j_k} a(v-w) f(w) \dd w \right|\\
        &\, +\sum_{i=1}^{k-1} \int_{|w|=|v|/2} |\partial_{j_1 \cdots j_i} a(v-w)||\partial_{j_{i+2} \cdots j_k} f(w)| \dd \sigma(w).
    \end{align*}
    The first term is bounded by
    \begin{equation*}
        \int_{|w| \leq |v|/2} \frac{f(w)}{|v-w|^{k+1}} \dd w \leq 2^{k+1} |v|^{-k-1} \int f(w) \dd w \leq C \langle v \rangle^{-k-1}.
    \end{equation*}
    For the second term, each integral is bounded by
    \begin{equation*}
        C_0 \int_{|w|=|v|/2} \frac{\langle w \rangle^{k-i}}{|v-w|^{i+1}} e^{-c_0|w|^2} \dd \sigma(w) \leq C \langle v \rangle^{k+2} e^{-c_0|v|^2} \leq C \langle v \rangle^{-k-1}.
    \end{equation*}
    This proves the first part. For $|w| \geq |v|/2$, we bound it directly by
    \begin{align*}
        &\, C_0 \int_{|w| \geq |v|/2} |v-w|^{-2} \langle w \rangle^{k-1} e^{-c_0|w|^2} \dd w\\
        \leq &\, C e^{-c_0|v|^2} \left( \int_{|v-w| \leq 1} |v-w|^{-2} \dd w+ \int_{|v-w| \geq 1} \langle w \rangle^{k-1} e^{-c_0|w|^2} \dd w \right)\\
        \leq &\, C \langle v \rangle^{-k-1}.
    \end{align*}
    This proves the second part and thus completes the proof.
\end{proof}

Next we prove another Bernstein differential inequality.

\begin{lemma}[Bernstein differential inequality]\label{lem:bernstein-differential-inequality-ii}
    For any ordered multi-index $I=(j_1, \cdots, j_m)$, denote by $|I|=m$ and $\partial_I f=\partial_{j_1 \cdots j_m} f$. Under the assumptions of Proposition \ref{prop:higher-order-logarithmic-estimates}, there exists a constant $C>0$ depending only on the initial bounds $H_0, I_0, L_0, L_1, \cdots, L_m$, such that
    \begin{equation*}
        (\partial_t-\cL) \frac{|\nabla^m f|^2}{f} \leq -\frac{1}{f} \sum_{|I|=m} \overline a:(\nabla \partial_I f-\partial_I f \cdot \nabla \log f)^{\otimes 2}+C \left( \langle v \rangle^{-1} \frac{|\nabla^m f|^2}{f}+\langle v \rangle^{2m-1} f \right).
    \end{equation*}
\end{lemma}

\begin{proof}
    By the Leibniz formula and the Landau equation \eqref{eq:landau-equation}, we have
    \begin{equation*}
        \partial_t \partial_I f=\partial_I \left( \overline a: \nabla^2 f-\overline c f \right)=\sum_{J \subset I} \partial_J \overline a: \nabla^2 \partial_{I \setminus J} f-\sum_{J \subset I} \partial_J \overline c \cdot \partial_{I \setminus J} f.
    \end{equation*}
    The terms with $J=\emptyset$ are equal to $\cL \partial_I f$. We single them out and write
    \begin{equation*}
        \partial_t \partial_I f=\cL \partial_I f+\sum_{\emptyset \neq J \subset I} \partial_J \overline a: \nabla^2 \partial_{I \setminus J} f-\sum_{\emptyset \neq J \subset I} \partial_J \overline c \cdot \partial_{I \setminus J} f.
    \end{equation*}
    Denote by $S_I$ the sum of the last two remainder terms. Now by the Leibniz formula, we write
    \begin{align*}
        (\partial_t-\cL) \frac{|\partial_I f|^2}{f}=&\, -\frac{|\partial_I f|^2}{f^2} (\partial_t f-\cL f)+\frac{2}{f} \partial_I f \left( \partial_t \partial_I f-\cL \partial_I f \right)-\frac{2}{f} \overline a: (\nabla \partial_I f-\partial_I f \cdot \nabla \log f)^{\otimes 2}\\
        =&\, -\frac{2}{f} \overline a: (\nabla \partial_I f-\partial_I f \cdot \nabla \log f)^{\otimes 2}+\frac{2}{f} \partial_I f \cdot S_I.
    \end{align*}
    Therefore, it suffices to control the remainder term $\partial_I f \cdot S_I$. The key step is to control the terms with $|J|=1$, where there are $m+1$ derivatives acting on $f$ in $\nabla^2 \partial_{I \setminus J} f$. This is where the quadratic dissipation term must enter. Denote by $\Theta_I=\nabla \partial_I f-\partial_I f \cdot \nabla \log f$ for simplicity. On one hand, by Lemma \ref{lem:preliminary-estimates} (4), we have the following lower bound on the dissipation term:
    \begin{equation*}
        \overline a: \Theta_I \otimes \Theta_I \geq C^{-1} \left( \langle v \rangle^{-1} |Q \Theta_I|^2+\langle v \rangle^{-3} |P \Theta_I|^2 \right).
    \end{equation*}
    On the other hand, for the remainder terms with $|J|=1$, we sum up in $|I|=m$ and write
    \begin{align*}
        \sum_{|I|=m} \sum_{J \subset I, |J|=1} \partial_I f \cdot \left( \partial_J \overline a: \nabla^2 \partial_{I \setminus J} f \right)=&\, m \sum_{|J|=1} \sum_{|K|=m-1} \partial_J \partial_K f \cdot \left( \partial_J \overline a: \nabla^2 \partial_K f \right)\\
        =&\, m \sum_{|K|=m-1} \nabla \partial_K f \cdot \nabla \overline a: \nabla^2 \partial_K f.
    \end{align*}
    For simplicity, denote by $B_K=\nabla \partial_K f \cdot \nabla \overline a$ and $H_K=\nabla^2 \partial_K f$ and notice that $H_K$ is symmetric. To pair with the anisotropic lower bound, we apply the decomposition
    \begin{align*}
        B_K:H_K=&\, (PB_KP+QB_KP+PB_KQ+QB_KQ): H_K\\
        =&\, (PB_KP):(PH_K)+(QB_K+QB_KP):(QH_K),
    \end{align*}
    where in the second line we decompose $H_K$ and use the fact that $(PA):(QB)=0$ for any matrices $A,B$ since $PQ=QP=0$. By Lemma \ref{lem:preliminary-estimates} (3) and Lemma \ref{lem:anisotropic-estimates} (1), we have
    \begin{equation*}
        |PB_KP| \leq C \langle v \rangle^{-3} |\nabla \partial_K f|, \quad |QB_K|+|QB_KP| \leq 2|B_K| \leq C \langle v \rangle^{-2} |\nabla \partial_K f|.
    \end{equation*}
    As for $H_K=\nabla^2 \partial_K f$, each of its column is equal to some $\nabla \partial_I f=\Theta_I+\partial_I f \cdot \nabla \log f$ for some $K \subset I$ with $|I|=m$. Therefore, we have
    \begin{equation*}
        |PH_K| \leq \sum_{K \subset I, |I|=m} \left( |P \Theta_I|+|\partial_I f||\nabla \log f| \right), \quad |QH_K| \leq \sum_{K \subset I, |I|=m} \left( |Q \Theta_I|+|\partial_I f||\nabla \log f| \right).
    \end{equation*}
    In conclusion, by the Cauchy--Schwarz inequality and the logarithmic gradient estimate, we get
    \begin{align*}
        |B_K:H_K| \leq &\, C |\nabla \partial_K f| \sum_{K \subset I, |I|=m} \left( \langle v \rangle^{-3} |P \Theta_I|+\langle v \rangle^{-2} |Q \Theta_I|+\langle v \rangle^{-2} |\nabla \log f| |\partial_I f| \right)\\
        \leq &\, C \left( \sum_{|I|=m} \overline a: \Theta_I \otimes \Theta_I \right)^{1/2} \cdot \left( \langle v \rangle^{-3} \sum_{|I|=m} |\partial_I f|^2 \right)^{1/2}+C \langle v \rangle^{-1} \sum_{|I|=m} |\partial_I f|^2.
    \end{align*}
    Summing up in $K$ and applying the Cauchy--Schwarz inequality again, we have the following bound:
    \begin{align*}
        &\, \frac{2}{f} \sum_{|I|=m} \left| \partial_I f \cdot \left( \sum_{J \subset I, |J|=1} \partial_J \overline a: \nabla^2 \partial_{I \setminus J} f \right) \right|\\
        \leq &\, \frac{1}{f} \sum_{|I|=m} \overline a: (\nabla \partial_I f-\partial_I f \cdot \nabla \log f)^{\otimes 2}+C \langle v \rangle^{-1} \frac{|\nabla^m f|^2}{f}.
    \end{align*}
    This solves the hardest part and the remaining terms are controlled directly. For $|J|=2$, the derivatives on $f$ in $\nabla^2 \partial_{I \setminus J} f$ have order $m$, so by Lemma \ref{lem:higher-order-derivative-estimate}, we have
    \begin{equation*}
        \frac{2}{f} \sum_{|I|=m} \left| \partial_I f \cdot \left( \sum_{J \subset I, |J|=2} \partial_J \overline a: \nabla^2 \partial_{I \setminus J} f \right) \right| \leq C \langle v \rangle^{-2} \frac{|\nabla^m f|^2}{f}.
    \end{equation*}
    For $|J|=\ell \geq 3$, the derivatives on $f$ in $\nabla^2 \partial_{I \setminus J} f$ have order $m-\ell+2 \leq m-1$, so by Lemma \ref{lem:higher-order-derivative-estimate} and the induction hypothesis and the Cauchy--Schwarz inequality, we have
    \begin{equation*}
        \frac{2}{f} \sum_{|I|=m} \left| \partial_I f \cdot \left( \sum_{J \subset I, |J|=\ell} \partial_J \overline a: \nabla^2 \partial_{I \setminus J} f \right) \right| \leq C \left( \langle v \rangle^{-1} \frac{|\nabla^m f|^2}{f}+ \langle v \rangle^{2m-1} f \right).
    \end{equation*}
    Finally, we estimate the terms involving $\overline c$. Since $\overline c=-8\pi f$, we control them directly by
    \begin{align*}
        \frac{2}{f} \sum_{|I|=m} \left| \partial_I f \cdot \left( \sum_{\emptyset \neq J \subset I} \partial_J \overline c \cdot \partial_{I \setminus J} f \right) \right| &\, \leq \frac{C}{f} |\nabla^m f| \sum_{\ell=1}^m |\nabla^\ell f| |\nabla^{m-\ell} f|\\
        &\, \leq C \left( \langle v \rangle^{-1} \frac{|\nabla^m f|^2}{f}+ \langle v \rangle^{2m-1} f \right)
    \end{align*}
    by the induction hypothesis and the Cauchy--Schwarz inequality. Combining all these estimates, we arrive at
    \begin{equation*}
        (\partial_t-\cL) \frac{|\nabla^m f|^2}{f} \leq -\frac{1}{f} \sum_{|I|=m} \overline a: \Theta_I^{\otimes 2}+C \left( \langle v \rangle^{-1} \frac{|\nabla^m f|^2}{f}+\langle v \rangle^{2m-1} f \right).
    \end{equation*}
    This completes the proof.
\end{proof}

Now we are ready to prove Proposition \ref{prop:higher-order-logarithmic-estimates}.

\begin{proof}[Proof of Proposition \ref{prop:higher-order-logarithmic-estimates}]
    We continue the induction process and start with the following identity given by the product rule.
    \begin{equation*}
        (\partial_t-\cL_p) \frac{|\nabla^j f|^2}{f^2}=\frac{1}{f} (\partial_t-\cL) \frac{|\nabla^j f|^2}{f}.
    \end{equation*}
    Now we apply the Bernstein differential inequality in Lemma \ref{lem:bernstein-differential-inequality-ii} for $j=m$. Noticing $\displaystyle \Theta_I=f \nabla \frac{\partial_I f}{f}$, we have
    \begin{align*}
        (\partial_t-\cL_p) \frac{|\nabla^j f|^2}{f^2} \leq &\, -\frac{1}{f^2} \sum_{|I|=j} \overline a: \Theta_I \otimes \Theta_I+C \left( \langle v \rangle^{-1} \frac{|\nabla^j f|^2}{f^2}+\langle v \rangle^{2j-1} \right)\\
        \leq &\, -\sum_{|I|=j} \overline a: \left( \nabla \frac{\partial_I f}{f} \right)^{\otimes 2}+C \left( \langle v \rangle^{-1} \frac{|\nabla^j f|^2}{f^2}+\langle v \rangle^{2j-1} \right).
    \end{align*}
    The same estimate also holds for $j=m-1$. Indeed, Lemma \ref{lem:bernstein-differential-inequality-ii} also holds for $m-1$ when $m \geq 3$. For the remaining case $m=2$ and $j=1$, from the last identity in the proof of Lemma \ref{lem:bernstein-identity}, we have
    \begin{equation*}
        (\partial_t-\cL_p) \frac{|\nabla f|^2}{f^2} =-2 \tr(H \overline a H)+2p \cdot \nabla \overline a:(H+p \otimes p)-2\nabla \overline c \cdot p.
    \end{equation*}
    By the estimate of $\nabla \overline a:H$ in the proof of Lemma \ref{lem:bernstein-differential-inequality} and the logarithmic gradient estimate, we get
    \begin{equation*}
        (\partial_t-\cL_p) \frac{|\nabla f|^2}{f^2} \leq -\sum_{|I|=1} \overline a: \left( \nabla \frac{\partial_I f}{f} \right)^{\otimes 2}+C \left( \langle v \rangle^{-1} \frac{|\nabla f|^2}{f^2}+\langle v \rangle \right).
    \end{equation*}
    This proves the same estimate for $m=2$ and $j=1$. Now for any weight function $\omega=\omega(v)$, by the product rule, we have
    \begin{align*}
        (\partial_t-\cL_p) \left( \omega \frac{|\nabla^j f|^2}{f^2} \right) \leq &\, \omega \left( -\sum_{|I|=j} \overline a: \left( \nabla \frac{\partial_I f}{f} \right)^{\otimes 2}+C \left( \langle v \rangle^{-1} \frac{|\nabla^j f|^2}{f^2}+\langle v \rangle^{2j-1} \right) \right)\\
        -&\, \cL_p \omega \cdot \frac{|\nabla^j f|^2}{f^2}+2 \overline a: \nabla \omega \otimes \nabla \frac{|\nabla^j f|^2}{f^2}.
    \end{align*}
    For the last cross term, by the Cauchy--Schwarz inequality, we bound it by
    \begin{align*}
        2 \overline a: \nabla \omega \otimes \nabla \frac{|\nabla^j f|^2}{f}=&\, 4 \sum_{|I|=j} \overline a: \nabla \omega \otimes \nabla \frac{\partial_I f}{f} \cdot \frac{\partial_I f}{f}\\
        \leq &\, \frac{\omega}{2} \sum_{|I|=j} \overline a:\left( \nabla \frac{\partial_I f}{f} \right)^{\otimes 2}+C \frac{\overline a:\nabla \omega \otimes \nabla \omega}{\omega} \frac{|\nabla^j f|^2}{f^2}.
    \end{align*}
    Now we consider the two choices $\omega=\langle v \rangle^{-2j}$ or $\omega=\xi_R^2 \langle v \rangle^{-2j}$, with $\xi_R$ the truncation function used in the proof of the logarithmic gradient estimate. By the derivative estimates of $\xi_R$ and Lemma \ref{lem:preliminary-estimates} and the logarithmic gradient estimate, we have the following bounds for both choices:
    \begin{equation*}
        |\cL_p \omega| \leq C \langle v \rangle^{-2j-1}, \quad \frac{\overline a:\nabla \omega \otimes \nabla \omega}{\omega} \leq C \langle v \rangle^{-2j-3} \text{ on } \{\omega>0\}.
    \end{equation*}
    Therefore, we conclude by
    \begin{equation*}
        (\partial_t-\cL_p) \left( \omega \frac{|\nabla^j f|^2}{f^2} \right) \leq -\frac{\omega}{2} \sum_{|I|=j} \overline a:\left( \nabla \frac{\partial_I f}{f} \right)^{\otimes 2}+C \langle v \rangle^{-1} \left( \omega \frac{|\nabla^j f|^2}{f^2}+1 \right).
    \end{equation*}
    The dissipation at order $m-1$ is enough to cancel the remainder term at order $m$. Indeed, by Lemma \ref{lem:preliminary-estimates} (4) and the Cauchy--Schwarz inequality and the logarithmic gradient estimate, we get
    \begin{align*}
        \sum_{|I|=m-1} \overline a: \left( \nabla \frac{\partial_I f}{f} \right)^{\otimes 2} \geq &\, c \langle v \rangle^{-3} \sum_{|I|=m-1} \left| \frac{\nabla \partial_I f}{f}-\frac{\partial_I f}{f} \cdot \nabla \log f \right|^2\\
        \geq &\, c \langle v \rangle^{-3} \frac{|\nabla^m f|^2}{f^2}-C \langle v \rangle^{-1} \frac{|\nabla^{m-1} f|^2}{f^2}.
    \end{align*}
    Also, by the induction hypothesis and the Fa\`a di Bruno inequality, we already have $\displaystyle \left| \frac{\nabla^{m-1} f}{f} \right| \leq C \langle v \rangle^{m-1}$. Therefore, denoting by $\displaystyle W_j=\langle v \rangle^{-2j} \frac{|\nabla^j f|^2}{f^2}$, we have
    \begin{equation*}
        (\partial_t-\cL_p) W_{m-1} \leq -c \langle v \rangle^{-1} W_m+C \langle v \rangle^{-1}, \quad (\partial_t-\cL_p) (\xi_R^2 W_m) \leq C \langle v \rangle^{-1} (\xi_R^2 W_m+1).
    \end{equation*}
    Combining the two inequalities, we have for some $C_0,C>0$,
    \begin{equation*}
        (\partial_t-\cL_p) (\xi_R^2 W_m+C_0 W_{m-1}) \leq (C-W_m) \langle v \rangle^{-1} \text{ on } \{\xi_R>0\}.
    \end{equation*}
    Recall that the induction hypothesis gives $W_{m-1} \leq C_{m-1}$ for some constant $C_{m-1}>0$. Therefore, the maximum of $\xi_R^2 W_m+C_0 W_{m-1}$ must be attained. By the initial assumption, its initial maximum is bounded by some constant $C_m>0$. If the maximum is greater than $C_0C_{m-1}+C+C_m$, then it must be attained at where $\xi_R>0$ and $t>0$. By the maximum principle, we must have
    \begin{equation*}
        0 \leq (\partial_t-\cL_p) (\xi_R^2 W_m+C_0 W_{m-1}) \leq (C-W_m) \langle v \rangle^{-1},
    \end{equation*}
    which contradicts with the induction hypothesis. Therefore, we conclude by
    \begin{equation*}
        \xi_R^2 W_m=\xi_R^2 \langle v \rangle^{-2m} \frac{|\nabla^m f|^2}{f^2} \leq C_0C_{m-1}+C+C_m.
    \end{equation*}
    For any fixed $v$, choose $R=2\langle v \rangle$ and we have $W_m \leq C$. By the Fa\`a di Bruno inequality and the induction hypothesis, this completes the proof.
\end{proof}

\section{Energy localization and time evolution of relative entropy}\label{sec:entropy-evolution}

In this section, we apply an energy localization argument to the particle density $F_N$. The intuitive target is to remove the high-energy configurations and reduce to the case where $F_N $ is supported in a low-energy region. To this end, we decompose the particle density $F_N$ into two parts according to the conserved energy of the configuration. The high-energy contribution is controlled directly by comparing with the Maxwellian equilibrium. Therefore, it remains to control the low-energy contribution, where we compute its time evolution as in the standard relative entropy method \cite{jabin2016mean,jabin2018quantitative}. This step reduces our main result Theorem \ref{thm:finite-time-relative-entropy} to a defect estimate Proposition \ref{prop:defect-estimate}, which is to be proved in Sections \ref{sec:collision-flux} and \ref{sec:defect-estimates}.

\subsection{Energy localization and high-energy contribution}\label{subsec:energy-localization}

The particle system preserves the pointwise kinetic energy. Consequently, any energy localized particle density evolves under the same Landau master equation as the true particle density. The following definition gives the precise meaning of energy localization.

\begin{definition}[Energy localization]\label{def:energy-localization}
    For any configuration $V=(v_1, \cdots, v_N)$, define its total energy as
    \begin{equation*}
        \cE_N(V)=\sum_{i=1}^N \langle v_i \rangle^2=N+\sum_{i=1}^N |v_i|^2.
    \end{equation*}
    For any energy threshold $K \geq 1$, the low-energy region is denoted by
    \begin{equation*}
        E_{K,N}=\left\{ V \in \R^{3N}: \cE_N(V) \leq KN \right\}.
    \end{equation*}
    To define the localized particle density, we fix a smooth function $\xi:[0,\infty) \to [0, 1]$ such that
    \begin{equation*}
        \xi|_{[0,K-1]} \equiv 1, \quad \xi|_{[K,\infty)} \equiv 0,
    \end{equation*}
     and define the associated localization function
    \begin{equation*}
        \Phi_N(V)=\xi \left( \frac{\cE_N(V)}{N} \right).
    \end{equation*}
    The low-energy and high-energy particle density functions are defined respectively as
    \begin{equation*}
        F_{N,+}(t)=\frac{\Phi_N F_N(t)}{p_N}, \quad F_{N,-}(t)=\frac{(1-\Phi_N) F_N(t)}{q_N},
    \end{equation*}
    where $p_N$ and $q_N$ are the total mass of two regions
    \begin{equation*}
        p_N=\int \Phi_N f_0^{\otimes N} \dd V, \quad q_N=\int (1-\Phi_N) f_0^{\otimes N} \dd V=1-p_N.
    \end{equation*}
    In particular, the low-energy particle density $F_{N,+}$ is supported in the low-energy region $E_{K,N}$.
\end{definition}

By conservation of mass and energy of the particle system, we deduce that $F_{N,+}$ and $F_{N,-}$ solve the same Landau master equation as the true particle density, and that $p_N$ and $q_N$ are independent of time.

The next lemma shows that we can choose a large threshold $K$ depending only on $L_0$ and independent of $N$ and $t$, such that the mass and energy of the high-energy particle density are exponentially small in $N$.

\begin{lemma}[Energy tail estimate]\label{lem:energy-tail}
    Under the Gaussian upper bound condition on $f_0$ in Assumption \ref{ass:initial-density} (3), there exist constants $K,c,C>0$ depending only on $L_0$, such that
    \begin{align*}
        \int_{\{\cE_N>(K-1)N\}} F_N(t) \dd V &\, \leq e^{-cN},\\
        \int_{\{\cE_N>(K-1)N\}} \cE_N F_N(t) \dd V &\, \leq CN e^{-cN}.
    \end{align*}
    In particular, we have $q_N \leq e^{-cN}$ and $p_N \geq 1-e^{-cN}$.
\end{lemma}

\begin{proof}
    By the Gaussian upper bound on $f_0$, we can choose $\theta=1/(2L_0)>0$ such that
    \begin{equation*}
        M_\theta=\int e^{\theta \langle v \rangle^2} f_0(v) \dd v < \infty, \quad L_\theta=\int \langle v \rangle^2 e^{\theta \langle v \rangle^2} f_0(v) \dd v < \infty.
    \end{equation*}
    By the Markov inequality, we have
    \begin{align*}
        \int_{\{\cE_N > (K-1)N\}} f_0^{\otimes N} \dd V &\, \leq e^{-\theta (K-1)N} \int e^{\theta \cE_N} f_0^{\otimes N} \dd V= e^{-\theta(K-1)N} M_\theta^N,\\
        \int_{\{\cE_N > (K-1)N\}} \cE_N f_0^{\otimes N} \dd V &\, \leq e^{-\theta (K-1)N} \int \cE_N e^{\theta \cE_N} f_0^{\otimes N} \dd V=e^{-\theta (K-1)N} NL_\theta M_\theta^{N-1}.
    \end{align*}
    We choose $K$ sufficiently large depending only on $L_0$ such that $c=\theta(K-1)-\log M_\theta \geq 2$. This implies the desired estimates.
\end{proof}

Hereinafter we fix the energy threshold $K$ as in Lemma \ref{lem:energy-tail}. Now we give a quick exponential-in-$N$ estimate for the high-energy contribution using a comparison with the Maxwellian equilibrium. This reduces the problem to the estimate of the low-energy relative entropy.

\begin{lemma}[Relative entropy for high-energy contribution]\label{lem:high-energy-entropy}
    Under the Gaussian upper bound condition on $f_0$ in Assumption \ref{ass:initial-density} (3), there exist constants $c,C>0$ depending only on $L_0$, such that for the high-energy particle density $F_{N,-}$, we have
    \begin{equation*}
        q_N H_N(F_{N,-}(t)|f_t^{\otimes N}) \leq Ce^{-cN}.
    \end{equation*}
    For the low-energy particle density $F_{N,+}$, the initial relative entropy satisfies
    \begin{equation*}
        H_N(F_{N,+}(0)|f_0^{\otimes N}) \leq \frac{C}{N} e^{-cN}.
    \end{equation*}
\end{lemma}

\begin{proof}
    Denote by
    \begin{equation*}
        M(v)=\frac{1}{(2\pi)^{3/2}} e^{-\frac{|v|^2}{2}}
    \end{equation*}
    the standard Gaussian distribution. The tensorized solution $M^{\otimes N}$ is an equilibrium state of the Landau master equation. By monotonicity of relative entropy with respect to $M^{\otimes N}$, we have
    \begin{equation*}
        H_N(F_{N,-}(t)|M^{\otimes N}) \leq H_N(F_{N,-}(0)|M^{\otimes N}).
    \end{equation*}
    By direct computations, we write
    \begin{align*}
        q_N H_N(F_{N,-}(0)|M^{\otimes N}) &\, =\frac{1}{N} \int (1-\Phi_N) f_0^{\otimes N} \log \frac{(1-\Phi_N) f_0^{\otimes N}}{q_N M^{\otimes N}} \dd V\\
        &\, \leq -\frac{1}{N} q_N \log q_N+\frac{1}{N} \int (1-\Phi_N) f_0^{\otimes N} \log \frac{f_0^{\otimes N}}{M^{\otimes N}} \dd V
    \end{align*}
    Using the Gaussian upper bound of $f_0$ and Lemma \ref{lem:energy-tail}, this is bounded by
    \begin{equation*}
        Ce^{-cN}+\frac{C}{N} \int_{\cE_N>(K-1)N} \cE_N f_0^{\otimes N} \dd V \leq Ce^{-cN}.
    \end{equation*}
    Also, by the Gaussian lower bound of $f_t$ from Proposition \ref{prop:logarithmic-growth}, we have
    \begin{equation*}
        q_N \frac{1}{N} \int F_{N,-}(t) \log \frac{M^{\otimes N}}{f_t^{\otimes N}} \dd V \leq \frac{C}{N} \int_{\cE_N>(K-1)N} \cE_N F_N(t) \dd V \leq Ce^{-cN}.
    \end{equation*}
    Combining these two estimates, we conclude by
    \begin{equation*}
        q_N H_N(F_{N,-}(t)|f_t^{\otimes N})=q_N H_N(F_{N,-}(t)|M^{\otimes N})+q_N \frac{1}{N} \int F_{N,-}(t) \log \frac{M^{\otimes N}}{f_t^{\otimes N}} \leq Ce^{-cN}.
    \end{equation*}
    For the low-energy particle density, we compute the relative entropy directly as
    \begin{equation*}
        H_N(F_{N,+}(0)|f_0^{\otimes N})=\frac{1}{N p_N} \int \Phi_N f_0^{\otimes N} \log \Phi_N  \dd V-\frac{\log p_N}{N} \leq -\frac{\log p_N}{N} \leq \frac{C}{N} e^{-cN}.
    \end{equation*}
\end{proof}

By convexity of relative entropy and Lemma \ref{lem:high-energy-entropy}, we now have
\begin{equation}\label{eq:branch-transfer}
    \begin{aligned}
        H_N(F_N(t)|f_t^{\otimes N}) &\, \leq p_N H_N(F_{N,+}(t)|f_t^{\otimes N})+q_N H_N(F_{N,-}(t)|f_t^{\otimes N})\\
        &\, \leq H_N(F_{N,+}(t)|f_t^{\otimes N})+Ce^{-cN}.
    \end{aligned}
\end{equation}
The high-energy contribution is exponentially small, and thus it remains to estimate the relative entropy for the low-energy particle density.

\subsection{Time evolution of the low-energy relative entropy}\label{subsec:time-evolution}

We now derive the time evolution of the relative entropy on the low-energy region. For simplicity, we now write $F_N$ for the low-energy particle density $F_{N,+}$ in Definition \ref{def:energy-localization}, as it shares the same dynamics with the true particle density $F_N$. We emphasize that $F_{N,+}$ is supported in the low-energy region $E_{K,N}$.

\begin{lemma}[Time evolution of the low-energy relative entropy]\label{lem:entropy-evolution}
    Let $F_N$ be any weak solution of the Landau master equation. Then we have
    \begin{equation*}
        H_N(F_N(t)|f_t^{\otimes N}) \leq H_N(F_N(0)|f_0^{\otimes N})+\int_0^t \left[ -\cD_N(F_N(s)|f_s^{\otimes N})+\int V_N F_N(s) \dd V \right] \dd s.
    \end{equation*}
    Here $\cD_N$ is a nonnegative normalized relative entropy dissipation functional
    \begin{equation*}
        \cD_N(F_N|f^{\otimes N})=\frac{1}{N^2} \sum_{i<j} \int a(v_i-v_j): \left( (\nabla_{v_i}-\nabla_{v_j}) \log \frac{F_N}{f^{\otimes N}} \right)^{\otimes 2} F_N \dd V,
    \end{equation*}
    and $V_N$ is a mean-field defect functional
    \begin{equation*}
        V_N(V)=\frac{1}{N^2} \sum_{i<j} \phi(v_i,v_j)- \frac{1}{N} \sum_{i=1}^N \psi(v_i),
    \end{equation*}
    where we have
    \begin{equation*}
        \phi(v,w)=\frac{(\nabla_v-\nabla_w) \cdot \left( a(v-w) \cdot (\nabla_v-\nabla_w) f(v)f(w) \right)}{f(v)f(w)}=\frac{Q(f,f)(v,w)}{f(v)f(w)}
    \end{equation*}
    and
    \begin{equation*}
        \psi(v)=\int \phi(v,w) f(w) \dd w=\frac{q(f)(v)}{f(v)}.
    \end{equation*}
\end{lemma}

\begin{proof}
    We start with the definition of relative entropy and the Landau master equation.
    \begin{align*}
        \frac{\dd}{\dd t} H_N(F_N|f^{\otimes N}) &\, =\frac{1}{N} \int \partial_t F_N \log \frac{F_N}{f^{\otimes N}} \dd V-\frac{1}{N} \int F_N \partial_t \log f^{\otimes N} \dd V\\
        &\, =\frac{1}{N} \int \cL_N F_N \log \frac{F_N}{f^{\otimes N}} \dd V-\frac{1}{N} \sum_{i=1}^N \int \partial_t \log f(v_i) F_N \dd V.
    \end{align*}
    Here we recall the definition of the linear operator $\cL_N$ in \eqref{eq:landau-master-equation}. Using integration by parts, the first term is equal to
    \begin{align*}
        &\, -\frac{1}{N^2} \sum_{i < j} \int a(v_i-v_j): (\nabla_{v_i}-\nabla_{v_j}) F_N \otimes (\nabla_{v_i}-\nabla_{v_j}) \log \frac{F_N}{f^{\otimes N}} \dd V\\
        =&\, -\cD_N(F_N|f^{\otimes N}) -\frac{1}{N^2} \sum_{i < j} \int a(v_i-v_j): (\nabla_{v_i}-\nabla_{v_j}) f^{\otimes N} \otimes (\nabla_{v_i}-\nabla_{v_j}) \frac{F_N}{f^{\otimes N}} \dd V.
    \end{align*}
    The dissipation term has been created. For the remaining part, another integration by parts gives
    \begin{equation*}
        -\frac{1}{N^2} \sum_{i<j} \int a(v_i-v_j): (\nabla_{v_i}-\nabla_{v_j}) f^{\otimes N} \otimes (\nabla_{v_i}-\nabla_{v_j}) \frac{F_N}{f^{\otimes N}} \dd V=\frac{1}{N^2} \sum_{i < j} \int \phi(v_i, v_j) F_N \dd V.
    \end{equation*}
    As for the second term, a direct computation shows $\psi(v)=\partial_t \log f(v)$. Combining these identities with the definition of $V_N$, we conclude that
    \begin{equation*}
        \frac{\dd}{\dd t} H_N(F_N|f^{\otimes N})=-\cD_N(F_N|f^{\otimes N})+\int V_N F_N \dd V.
    \end{equation*}
    This completes the proof.
\end{proof}

The key part of the relative entropy method is to control the defect term by the dissipation functional, the relative entropy and $o(1)$ error terms. The following proposition gives the exact estimate we need.

\begin{proposition}[Defect estimate]\label{prop:defect-estimate}
    Under Assumption \ref{ass:initial-density}, for any $R>0$, there exist constants $c_0,C_0>0$ depending only on the initial bounds $H_0, I_0, L_0, L_1, L_2$, such that
    \begin{equation*}
        \int V_N F_N \leq \cD_N(F_N|f^{\otimes N})+C_0 R \left( H_N(F_N|f^{\otimes N})+\frac{1}{N} \right)+C_0 e^{-c_0 R^2},
    \end{equation*}
    for any probability density $F_N$ supported in $E_{K,N}$.
\end{proposition}

We close this section by completing the proof of Theorem \ref{thm:finite-time-relative-entropy} assuming Proposition \ref{prop:defect-estimate}. The proof of Proposition \ref{prop:defect-estimate} is the main technical part and will occupy Sections \ref{sec:collision-flux} and \ref{sec:defect-estimates}.

\begin{proof}[Proof of Theorem \ref{thm:finite-time-relative-entropy} and Corollary \ref{cor:quantitative-propagation-of-chaos}]
    Combining the time evolution formula of low-energy relative entropy in Lemma \ref{lem:entropy-evolution} and the defect estimate in Proposition \ref{prop:defect-estimate}, we have
    \begin{equation*}
        H_N(F_{N,+}(t)|f_t^{\otimes N}) \leq H_N(F_{N,+}(0)|f_0^{\otimes N})+C_0 R \int_0^t \left( H_N(F_{N,+}(s)|f_s^{\otimes N}) +\frac{1}{N} \right) \dd s+C_0 e^{-c_0 R^2}t.
    \end{equation*}
    We choose $R=\sqrt{c_0^{-1} \log N}$ and define
    \begin{equation*}
        y_N(t)=H_N(F_{N,+}(t)|f_t^{\otimes N})+\frac{1}{N}.
    \end{equation*}
    Then we have
    \begin{equation*}
        y_N(t) \leq y_N(0)+C_0 \sqrt{\log N} \int_0^t y_N(s) \dd s+\frac{C_0}{N} t,
    \end{equation*}
    together with $y_N(0) \leq C/N$ by Lemma \ref{lem:high-energy-entropy}. By Gr\"onwall's inequality, we conclude by
    \begin{equation}\label{eq:localized-entropy-rate}
        H_N(F_{N,+}(t)|f_t^{\otimes N}) \leq \frac{C}{N}\exp \left( C \sqrt{\log N} t \right).
    \end{equation}
    Combining \eqref{eq:branch-transfer} with \eqref{eq:localized-entropy-rate} gives
    \begin{equation*}
        H_N(F_N(t)|f_t^{\otimes N}) \leq \frac{C}{N}\exp \left( C \sqrt{\log N} t \right).
    \end{equation*}
    This proves Theorem \ref{thm:finite-time-relative-entropy}. By exchangeability and superadditivity for relative entropy, we get
    \begin{equation*}
        H_k(F_{N,k}(t)|f_t^{\otimes k}) \leq H_N(F_N(t)|f_t^{\otimes N}) \leq \frac{C}{N}\exp \left( C \sqrt{\log N} t \right).
    \end{equation*}
    Using the Csisz\'ar--Kullback--Pinsker inequality, we deduce
    \begin{equation*}
        \|F_{N,k}(t)-f_t^{\otimes k}\|_{L^1} \leq \sqrt{2k H_k(F_{N, k}(t)|f_t^{\otimes k})} \leq C \exp \left( C \sqrt{\log N} t \right) \sqrt{\frac{k}{N}},
    \end{equation*}
    which proves Corollary \ref{cor:quantitative-propagation-of-chaos}.
\end{proof}

It remains to prove Proposition \ref{prop:defect-estimate} in the next two sections. We first develop a collision-flux rewriting of the defect functional and apply a velocity truncation to remove the large-velocity part in Section \ref{sec:collision-flux}. Then in Section \ref{sec:defect-estimates} we introduce the splitting configuration idea, and then develop a coercivity estimate for the entropy dissipation functional and a rare event estimate for the two parts of configurations, which altogether close the desired estimate.

\section{Collision-flux rewriting and velocity truncation}\label{sec:collision-flux}

In this section, we apply a collision-flux rewriting of the defect functional and truncate the functional at a large velocity threshold $R$. For the truncated large-velocity contribution, several Gaussian tail estimates give the desired control, and we thus reduce the defect estimate to the small-velocity region, which is to be estimated in Section \ref{sec:defect-estimates}.

\begin{definition}[Collision flux]\label{def:collision-flux}
    We define the antisymmetric collision flux as
    \begin{equation*}
        T(v,w)=a(v-w) \cdot (\nabla \log f(v)-\nabla \log f(w))
    \end{equation*}
    and its expectation as
    \begin{equation*}
        J(v)=\int T(v,w) f(w) \dd w.
    \end{equation*}
    We adopt the notation $T(v,v)=0$. Then we write
    \begin{align*}
        \phi(v,w)=&\, \frac{(\nabla_v-\nabla_w) \cdot (f(v)f(w) T(v,w))}{f(v)f(w)}\\
        =&\, (\nabla_v-\nabla_w) \cdot T(v,w)+T(v,w) \cdot (\nabla \log f(v)-\nabla \log f(w))
    \end{align*}
    and also
    \begin{equation*}
        \psi(v)=\frac{\nabla \cdot (f(v) J(v))}{f(v)}=\nabla \cdot J(v)+J(v) \cdot \nabla \log f(v).
    \end{equation*}
\end{definition}

Using the collision-flux notations, we have the following rewriting of the defect quantity.

\begin{lemma}[Defect term rewriting]\label{lem:defect-term-rewriting}
    The defect term to be estimated in Proposition \ref{prop:defect-estimate} is equal to
    \begin{equation*}
        \int V_N F_N=-\frac{1}{N} \sum_{i=1}^N \int F_N \nabla_{v_i} \log \frac{F_N}{f^{\otimes N}} \cdot \left( \frac{1}{N} \sum_{j=1}^N T(v_i,v_j)-J(v_i) \right).
    \end{equation*}
\end{lemma}

\begin{proof}
    We start with the original expression of the defect quantity and change it into the collision-flux notations.
    \begin{align*}
        \int V_N F_N=&\, \frac{1}{N^2} \sum_{i<j} \int \frac{F_N}{f^{\otimes N}} (\nabla_{v_i}-\nabla_{v_j}) \cdot \left( a(v_i-v_j) \cdot (\nabla_{v_i}-\nabla_{v_j}) f^{\otimes N} \right)\\
        &\, -\frac{1}{N} \sum_{i=1}^N \int \frac{F_N}{f^{\otimes N}} \nabla_{v_i} \cdot \left( f^{\otimes N} J(v_i) \right).
    \end{align*}
    By definition of $T(v,w)$ and symmetry, the first term is equal to
    \begin{equation*}
        \frac{1}{N^2} \sum_{i<j} \int \frac{F_N}{f^{\otimes N}} (\nabla_{v_i}-\nabla_{v_j}) \cdot \left( f^{\otimes N} T(v_i,v_j) \right)=\frac{1}{N} \sum_{i=1}^N \int \frac{F_N}{f^{\otimes N}} \nabla_{v_i} \cdot \left( f^{\otimes N} \frac{1}{N} \sum_{j=1}^N T(v_i,v_j) \right).
    \end{equation*}
    Integrating by parts in both terms gives the desired formula.
\end{proof}

Next we apply the large-velocity truncation at level $R$ to all these quantities.

\begin{definition}[Truncation]\label{def:truncation}
    We fix a compactly supported smooth truncation function $\chi:[0, \infty) \to [0, 1]$ which satisfies
    \begin{equation*}
        \chi|_{[0,1]} \equiv 1, \quad \chi|_{[2,\infty)} \equiv 0, \quad \|\chi'\|_{L^\infty} \leq C,
    \end{equation*}
    and define the rescaled truncation function $\chi_R(v)=\chi(\langle v \rangle/R)$ for any $R>0$. Define
    \begin{equation*}
        T_R(v,w)=\chi_R(v) \chi_R(w) T(v,w), \quad T^R(v,w)= \left( 1-\chi_R(v) \chi_R(w) \right) T(v,w).
    \end{equation*}
    Then we have $T=T_R+T^R$. We also split the function $J(v)$ by
    \begin{equation*}
        J_R(v)=\int T_R(v,w) f(w) \dd w, \quad J^R(v)=\int T^R(v,w) f(w) \dd w.
    \end{equation*}
    We also split $\phi(v,w)$ by
    \begin{align*}
        \phi_R(v,w)=(\nabla_v-\nabla_w) \cdot T_R(v,w)+T_R(v,w) \cdot (\nabla \log f(v)-\nabla \log f(w)),\\
        \phi^R(v,w)=(\nabla_v-\nabla_w) \cdot T^R(v,w)+T^R(v,w) \cdot (\nabla \log f(v)-\nabla \log f(w)),
    \end{align*}
    and also split $\psi(v)$ by
    \begin{equation*}
        \psi_R(v)=\frac{\nabla \cdot ( f(v) J_R(v) )}{f(v)}, \quad \psi^R(v)=\frac{\nabla \cdot ( f(v) J^R(v) )}{f(v)}.
    \end{equation*}
    By Lemma \ref{lem:defect-term-rewriting}, the defect term is also split into two parts $I_R+I^R$, where
    \begin{equation*}
        I_R=-\frac{1}{N} \sum_{i=1}^N \int F_N \nabla_{v_i} \log \frac{F_N}{f^{\otimes N}} \cdot \left( \frac{1}{N} \sum_{j=1}^N T_R(v_i,v_j)-J_R(v_i) \right),
    \end{equation*}
    and
    \begin{equation*}
        I^R=-\frac{1}{N} \sum_{i=1}^N \int F_N \nabla_{v_i} \log \frac{F_N}{f^{\otimes N}} \cdot \left( \frac{1}{N} \sum_{j=1}^N T^R(v_i,v_j)-J^R(v_i) \right).
    \end{equation*}
\end{definition}

The following elementary lemma collects the pointwise estimates for these new quantities.

\begin{lemma}[Pointwise estimates]\label{lem:pointwise-flux}
    Under Assumption \ref{ass:initial-density}, there exists a constant $C_0>0$ depending only on the initial bounds $H_0, I_0, L_0, L_1, L_2$, such that
    \begin{align}
        |T(v,w)| &\, \leq C_0 \min \left( \langle v \rangle^2, \langle w \rangle^2 \right), \label{eq:flux-bound}\\
        |\nabla_v T(v,w)| &\, \leq C_0 \frac{\langle v \rangle^2+\langle w \rangle^2}{|v-w|}, \label{eq:flux-derivative}\\
        |T(v,w) \cdot (\nabla \log f(v)-\nabla \log f(w))| &\, \leq C_0 \frac{\langle v \rangle^2 \langle w \rangle^2}{\langle v \rangle+\langle w \rangle}. \label{eq:pair-energy}
    \end{align}
\end{lemma}

\begin{proof}
    We start with the proof of \eqref{eq:flux-bound}. For the case $|v-w| \geq \langle v \rangle/2$, the logarithmic gradient estimate in Proposition \ref{prop:logarithmic-growth} gives
    \begin{equation*}
        |T(v,w)| \leq C_0 \frac{\langle v \rangle+\langle w \rangle}{|v-w|} \leq C_0 \langle w \rangle^2.
    \end{equation*}
    Otherwise, $\langle v \rangle$ and $\langle w \rangle$ are comparable. By the mean-value theorem and the logarithmic Hessian estimate in Proposition \ref{prop:logarithmic-growth}, we have
    \begin{equation*}
        |T(v,w)| \leq C_0 \left( \langle v \rangle^2+\langle w \rangle^2 \right) \leq C_0 \langle w \rangle^2.
    \end{equation*}
    Combining the two cases above and interchanging the variables prove \eqref{eq:flux-bound}. Differentiating in $T(v,w)$ gives
    \begin{equation*}
        \nabla_v T(v,w)=\nabla a(v-w) \cdot (\nabla \log f(v)-\nabla \log f(w))+a(v-w) \cdot \nabla^2 \log f(v).
    \end{equation*}
    Applying the mean-value theorem and the logarithmic Hessian estimate in Proposition \ref{prop:logarithmic-growth} as before, we prove \eqref{eq:flux-derivative}. For the last estimate \eqref{eq:pair-energy}, denote by $A=\max \left( \langle v \rangle, \langle w \rangle \right)$. For the case $|v-w| \geq A/2$, using the logarithmic gradient estimate in Proposition \ref{prop:logarithmic-growth}, the left-hand side is bounded by
    \begin{equation*}
        C_0 \frac{\left( \langle v \rangle+\langle w \rangle \right)^2}{|v-w|} \leq C_0A,
    \end{equation*}
    while the right-hand side is bounded below by $C_0A$. Otherwise, both $\langle v \rangle$ and $\langle w \rangle$ are comparable to $A$. By the logarithmic derivative estimates in Proposition \ref{prop:logarithmic-growth} and the mean-value theorem as before, we have
    \begin{equation*}
        |T(v,w) \cdot (\nabla \log f(v)-\nabla \log f(w))| \leq C_0A^3,
    \end{equation*}
    while the right-hand side is comparable to $A^3$. This completes the proof.
\end{proof}

Moreover, using the previous lemma, we can obtain a pointwise estimate for $\psi^R$.

\begin{lemma}[Large velocity pointwise estimate]\label{lem:large-velocity-pointwise}
    For the large-velocity part $\psi^R$, under Assumption \ref{ass:initial-density}, there exist constants $c_0, C_0>0$ depending only on the initial bounds $H_0, I_0, L_0, L_1, L_2$, such that
    \begin{equation*}
        |\psi^R(v)| \leq C_0 \langle v \rangle \1 _{\{\langle v \rangle >R\}}+C_0 e^{-c_0 R^2}.
    \end{equation*}
\end{lemma}

\begin{proof}
    We start with the definition of $\psi^R$.
    \begin{equation*}
        \psi^R(v)=J^R(v) \cdot \nabla \log f(v)+\nabla \cdot J^R(v).
    \end{equation*}
    We first prove the estimate for $\langle v \rangle \leq R$. By definition of $J^R$, we compute
    \begin{equation*}
        |J^R(v)| \leq \int_{\langle w \rangle \geq R} |T(v,w)| f(w) \dd w \quad \text{ and } \quad |\nabla \cdot J^R(v)| \leq \int_{\langle w \rangle \geq R} |\nabla_v \cdot T(v,w)| f(w) \dd w.
    \end{equation*}
    For the estimate of $J^R$, we apply $|T(v,w)| \leq C_0 \langle w \rangle^2$ in Lemma \ref{lem:pointwise-flux}. Also, for $\langle w \rangle \geq R$, we have the Gaussian tail estimate
    \begin{equation*}
        f(w) \leq C_0 e^{-c_0 |w|^2} \leq C_0 e^{-c_0 R^2} e^{-c_0 |w|^2}
    \end{equation*}
    by Proposition \ref{prop:logarithmic-growth}. Therefore, we conclude
    \begin{equation*}
        |J^R(v)| \leq C_0 e^{-c_0 R^2} \int \langle w \rangle^2 e^{-c_0 |w|^2} \dd w \leq C_0 e^{-c_0 R^2}.
    \end{equation*}
    For the estimate of $\nabla \cdot J^R$, we apply $|\nabla_v \cdot T(v,w)| \leq C_0 \langle w \rangle^2/|v-w|$ in Lemma \ref{lem:pointwise-flux} and the same Gaussian tail estimate.
    \begin{equation*}
        |\nabla \cdot J^R(v)| \leq C_0 e^{-c_0 R^2} \int \frac{\langle w \rangle^2}{|v-w|} e^{-c_0 |w|^2} \dd w \leq C_0 e^{-c_0 R^2}.
    \end{equation*}
    Therefore, we conclude the estimate for $\langle v \rangle \leq R$ by combining the two estimates with the logarithmic gradient estimate in Proposition \ref{prop:logarithmic-growth}.
    \begin{equation*}
        |\psi^R(v)| \leq C_0 e^{-c_0 R^2} \left( 1+C_0 \langle v \rangle \right) \leq C_0 e^{-c_0 R^2}.
    \end{equation*}
    Then we move to the estimate for $\langle v \rangle \geq R$. By definition of $J^R$, we compute
    \begin{equation*}
        |J^R(v)| \leq \int |T(v,w)| f(w) \dd w \quad \text{ and } \quad |\nabla \cdot J^R(v)| \leq C \int (|T(v,w)|+|\nabla_v \cdot T(v,w)|) f(w) \dd w.
    \end{equation*}
    For the estimate of $J^R$, we apply $|T(v,w)| \leq C_0 \langle w \rangle^2$ in Lemma \ref{lem:pointwise-flux} and $f(w) \leq C_0 e^{-c_0 |w|^2}$ in Proposition \ref{prop:logarithmic-growth} to get
    \begin{equation*}
        |J^R(v)| \leq C_0 \int \langle w \rangle^2 e^{-c_0 |w|^2} \dd w \leq C_0.
    \end{equation*}
    For the estimate of $\nabla \cdot J^R$, the first part follows exactly the same as the previous step, and for the second part we apply $|\nabla_v \cdot T(v,w)| \leq C_0 \langle w \rangle^2/|v-w|$ in Lemma \ref{lem:pointwise-flux} and the same Gaussian tail estimate.
    \begin{equation*}
        |\nabla \cdot J^R(v)| \leq C_0+C_0 \int \frac{\langle w \rangle^2}{|v-w|} e^{-c_0 |w|^2} \dd w.
    \end{equation*}
    To bound this integral, we split the integration domain into three parts. If $|w| \leq |v|/2$, then $|v-w| \geq |v|/2$, and thus we have
    \begin{equation*}
        \int_{|w| \leq |v|/2} \frac{\langle w \rangle^2}{|v-w|} e^{-c_0 |w|^2} \dd w \leq C_0 \langle v \rangle \int e^{-c_0 |w|^2} \dd w \leq C_0 \langle v \rangle.
    \end{equation*}
    For the remaining part, we split into two cases $|v-w| \leq 1$ and $|v-w| \geq 1$. In the first case we have $|v|/2 \leq |w| \leq |v|+1$, and thus
    \begin{align*}
        \int_{|w| \geq |v|/2, |v-w| \leq 1} \frac{\langle w \rangle^2}{|v-w|} e^{-c_0 |w|^2} \dd w \leq C_0 \langle v \rangle^2 e^{-c_0 |v|^2} \int_{|v-w| \leq 1} \frac{\dd w}{|v-w|} \leq C_0.
    \end{align*}
    In the second case the integral is bounded directly by
    \begin{equation*}
        \int \langle w \rangle^2 e^{-c_0 |w|^2} \dd w \leq C_0.
    \end{equation*}
    A simple bookkeeping gives $|\nabla \cdot J^R(v)| \leq C_0$. Therefore, we conclude the estimate for $\langle v \rangle \geq R$ by combining the two estimates with the logarithmic gradient estimate in Proposition \ref{prop:logarithmic-growth}.
    \begin{equation*}
        |\psi^R(v)| \leq C_0(1+C_0 \langle v \rangle) \leq C_0 \langle v \rangle.
    \end{equation*}
\end{proof}

We also prove some small velocity pointwise estimates for $J_R$ and $\psi_R$.

\begin{lemma}[Small velocity pointwise estimates]\label{lem:small-velocity-pointwise}
    For the small-velocity parts $J_R$ and $\psi_R$, under Assumption \ref{ass:initial-density}, there exist constants $c_0, C_0>0$ depending only on the initial bounds $H_0, I_0, L_0, L_1, L_2$, such that
    \begin{align}
        |J_R(v)|+|v \cdot J_R(v)| &\, \leq C_0, \label{eq:mean-flux}\\
        |\nabla J_R(v)|+|\nabla (v \cdot J_R(v))|+|\psi_R(v)| &\, \leq C_0 \langle v \rangle. \label{eq:mean-derivatives}
    \end{align}
\end{lemma}

\begin{proof}
    We start with the proof of \eqref{eq:mean-flux}. By the pointwise estimate of $T(v,w)$ in Lemma \ref{lem:pointwise-flux} and the Gaussian upper bound in Proposition \ref{prop:logarithmic-growth}, we compute
    \begin{equation*}
        |J_R(v)| \leq \int |T(v,w)| f(w) \dd w \leq C_0 \int \langle w \rangle^2 f(w) \dd w \leq C_0.
    \end{equation*}
    Also, recalling $T(v,w) \cdot (v-w)=0$, we write
    \begin{equation*}
        v \cdot J_R(v)=\int \chi_R(v) \chi_R(w) T(v,w) \cdot v f(w) \dd w=\int \chi_R(v) \chi_R(w) T(v,w) \cdot w f(w) \dd w.
    \end{equation*}
    Therefore, we obtain
    \begin{equation*}
        |v \cdot J_R(v)| \leq C \int |w||T(v,w)| f(w) \dd w \leq C_0 \int \langle w \rangle^3 f(w) \dd w \leq C_0.
    \end{equation*}
    This proves \eqref{eq:mean-flux}. For the derivative terms, we have
    \begin{equation*}
        |\nabla J_R(v)| \leq C \int (|T(v,w)|+|\nabla_v T(v,w)|) f(w) \dd w \leq C_0 \langle v \rangle,
    \end{equation*}
    which follows from the estimates in the proof of Lemma \ref{lem:large-velocity-pointwise}. Also, by the previous rewriting of $v \cdot J_R(v)$, we have
    \begin{equation*}
        |\nabla (v \cdot J_R(v))| \leq C \int (|T(v,w)|+|\nabla_v T(v,w)|) |w| f(w) \dd w.
    \end{equation*}
    For the first term, we estimate as before
    \begin{equation*}
        \int |T(v,w)| |w| f(w) \dd w \leq C_0 \int \langle w \rangle^3 f(w) \dd w \leq C_0.
    \end{equation*}
    For the second term, we apply the pointwise estimate of $\nabla_v T(v,w)$ in Lemma \ref{lem:pointwise-flux} and the Gaussian upper bound in Proposition \ref{prop:logarithmic-growth} to get
    \begin{equation*}
        \int |\nabla_v T(v,w)| |w| f(w) \dd w \leq C_0 \int \frac{\langle w \rangle^3}{|v-w|} e^{-c_0 |w|^2} \dd w.
    \end{equation*}
    We split the integration domain into two parts. If $|v-w| \geq 1$, then we estimate directly by
    \begin{equation*}
        \int_{|v-w| \geq 1} \frac{\langle w \rangle^3}{|v-w|} e^{-c_0 |w|^2} \dd w \leq \int \langle w \rangle^3 e^{-c_0 |w|^2} \dd w \leq C_0.
    \end{equation*}
    If $|v-w| \leq 1$, then $\langle w \rangle \leq C \langle v \rangle$ and thus
    \begin{equation*}
        \int_{|v-w| \leq 1} \frac{\langle w \rangle^3}{|v-w|} e^{-c_0 |w|^2} \dd w \leq C_0 \langle v \rangle \int_{|v-w| \leq 1} \frac{\dd w}{|v-w|} \leq C_0 \langle v \rangle.
    \end{equation*}
    Combining the two estimates gives the estimate for $\nabla (v \cdot J_R(v))$. Finally, the estimate of $\psi_R$ follows from the previous results and the logarithmic gradient estimate in Proposition \ref{prop:logarithmic-growth}.
    \begin{equation*}
        |\psi_R(v)| \leq |\nabla \cdot J_R(v)|+|J_R(v) \cdot \nabla \log f(v)| \leq C_0 \langle v \rangle.
    \end{equation*}
    This proves \eqref{eq:mean-derivatives}.
\end{proof}

Now we can prove the large velocity estimate for the defect term.

\begin{proposition}[Large velocity estimate]\label{prop:tail-defect}
    For any $\varepsilon>0$ and $R \geq 1$, the large-velocity defect quantity is bounded by
    \begin{equation*}
        I^R \leq \varepsilon \cD_N(F_N|f^{\otimes N})+C_\varepsilon \left( \frac{1}{R} H_N(F_N|f^{\otimes N})+ e^{-c_0 R^2} \right).
    \end{equation*}
\end{proposition}

\begin{proof}
    Recall the explicit formula
    \begin{equation*}
        I^R=-\frac{1}{N} \sum_{i=1}^N \int F_N \nabla_{v_i} \log \frac{F_N}{f^{\otimes N}} \cdot \left( \frac{1}{N} \sum_{j=1}^N T^R(v_i,v_j)-J^R(v_i) \right).
    \end{equation*}
    We bound the two terms respectively. By definition of $T^R$ and symmetry, the first term is equal to
    \begin{equation*}
        -\frac{1}{N^2} \sum_{i<j} \int F_N a(v_i-v_j): (\nabla_{v_i}-\nabla_{v_j}) \log \frac{F_N}{f^{\otimes N}} \otimes (\nabla \log f(v_i)-\nabla \log f(v_j)) \left( 1-\chi_R(v_i) \chi_R(v_j) \right).
    \end{equation*}
    By the Cauchy--Schwarz inequality and using the definition of $T^R$ again, we bound it by
    \begin{equation*}
        \leq \varepsilon \cD_N(F_N|f^{\otimes N})+\frac{C_\varepsilon}{N^2} \sum_{i<j} \int F_N \left( T^R(v_i,v_j) \cdot (\nabla \log f(v_i)-\nabla \log f(v_j)) \right).
    \end{equation*}
    By Lemma \ref{lem:pointwise-flux}, we have
    \begin{equation*}
        \frac{1}{N^2} \sum_{i<j} \left| T^R(v_i,v_j) \cdot (\nabla \log f(v_i)-\nabla \log f(v_j)) \right| \leq \frac{C_0}{N^2} \sum_{i<j} (1-\chi_R(v_i) \chi_R(v_j)) \frac{\langle v_i \rangle^2 \langle v_j \rangle^2}{\langle v_i \rangle+\langle v_j \rangle}.
    \end{equation*}
    Each summand is nonzero only if $\langle v_i \rangle \geq R$ or $\langle v_j \rangle \geq R$. Therefore, this is bounded by
    \begin{equation*}
        \leq \frac{C_0}{R} \frac{1}{N^2} \sum_{i<j} \langle v_i \rangle^2 \langle v_j \rangle^2 (\1_{\langle v_i \rangle \geq R}+\1_{\langle v_j \rangle \geq R}) \leq \frac{C_0}{R} \frac{1}{N} \sum_{i=1}^N \langle v_i \rangle^2 \1_{\langle v_i \rangle \geq R}
    \end{equation*}
    on $E_{K,N}$. For the second term, we rewrite it back into
    \begin{equation*}
        -\frac{1}{N} \sum_{i=1}^N \int F_N \psi^R(v_i)
    \end{equation*}
    and use Lemma \ref{lem:large-velocity-pointwise} to control it by
    \begin{equation*}
        \leq \frac{C_0}{N} \sum_{i=1}^N \int F_N \left( \langle v_i \rangle \1_{\langle v_i \rangle \geq R}+e^{-c_0 R^2} \right) \leq \frac{C_0}{R} \frac{1}{N} \sum_{i=1}^N \int F_N \langle v_i \rangle^2 \1_{\langle v_i \rangle \geq R}+C_0 e^{-c_0 R^2}.
    \end{equation*}
    Therefore, the large-velocity defect term is now bounded by
    \begin{equation*}
        I^R \leq \varepsilon \cD_N(F_N|f^{\otimes N})+\frac{C_\varepsilon}{R} \int F_N \frac{1}{N} \sum_{i=1}^N \langle v_i \rangle^2 \1_{\langle v_i \rangle \geq R}+C_0 e^{-c_0 R^2}.
    \end{equation*}
    It suffices to estimate the integral term. By the Donsker--Varadhan variational inequality, we have, for any $\eta>0$,
    \begin{align*}
        \int F_N \frac{1}{N} \sum_{i=1}^N \langle v_i \rangle^2 \1_{\langle v_i \rangle \geq R} \leq &\, \frac{1}{\eta} H_N(F_N|f^{\otimes N})+\frac{1}{\eta N} \log \int \exp \left( \eta \sum_{i=1}^N \langle v_i \rangle^2 \1_{\langle v_i \rangle \geq R} \right) f^{\otimes N}\\
        =&\, \frac{1}{\eta} H_N(F_N|f^{\otimes N})+ \frac{1}{\eta} \log \int e^{\eta \langle v \rangle^2 \1_{\langle v \rangle \geq R}} f.
    \end{align*}
    We choose $\eta=c_0/2$. By the Gaussian upper bound in Proposition \ref{prop:logarithmic-growth}, we have
    \begin{equation*}
        \int e^{\eta \langle v \rangle^2 \1_{\langle v \rangle \geq R}} f=1+\int_{\langle v \rangle \geq R} \left( e^{\eta \langle v \rangle^2}-1 \right) f \leq 1+C_0 \int_{\langle v \rangle \geq R} e^{-c_0 \langle v \rangle^2} \leq 1+C_0 e^{-c_0 R^2}.
    \end{equation*}
    Substituting this estimate into the variational inequality closes the proof.
\end{proof}

\section{Proof of Proposition \ref{prop:defect-estimate}}\label{sec:defect-estimates}

In this section, we complete the proof of Proposition \ref{prop:defect-estimate} by controlling the remaining small-velocity defect quantity $I_R$, which implies our first main result by the discussion in the end of Section \ref{sec:entropy-evolution}. The central idea is to split the configurations again according to their average weighted mass, momentum and covariance and estimate the two parts in different ways. For those configurations with such average weighted quantities close to the associated macroscopic quantities, we apply the coercivity estimate to the dissipation term in Proposition \ref{prop:collision-coercivity}. For the exceptional configurations, which form a rare event under $f^{\otimes N}$, the entropy cost estimate from Proposition \ref{prop:rare-event-entropy} absorbs a coarse estimate of order $N$.

\subsection{Splitting configurations}\label{subsec:splitting-configurations}

In this subsection, we give a precise definition of splitting configurations. We start with the weighted quantities for the particle system and the limiting equation.

\begin{definition}[Macroscopic quantities]\label{def:macroscopic-quantities}
    Denote by
    \begin{equation*}
        \zeta(v)=\left( m(v), n(v), S(v) \right)= \left( \eta(v), \eta(v) v, \eta(v) v \otimes v \right),
    \end{equation*}
    where we choose the weight function $\eta(v)=\langle v \rangle^{-3}$. Define its empirical mean and limiting expectation as
    \begin{equation*}
        \overline \zeta=\frac{1}{N} \sum_{i=1}^N \zeta(v_i)=(\overline m, \overline n, \overline S), \quad \zeta_f=\int \zeta(v) f(v) \dd v=(m_f, n_f, S_f).
    \end{equation*}
    Then the covariance matrix $Q$ in Proposition \ref{prop:collision-coercivity} is equal to
    \begin{equation*}
        Q=\frac{1}{N} \sum_{i=1}^N \eta_i v_i^\perp \otimes v_i^\perp=\overline S-\frac{\overline n \otimes \overline n}{\overline m},
    \end{equation*}
    and $\kappa$ is the sum of the two smallest eigenvalues of $Q$. The associated macroscopic quantities are
    \begin{equation*}
        Q_f=S_f-\frac{n_f \otimes n_f}{m_f}
    \end{equation*}
    and $\kappa_f$ the sum of the two smallest eigenvalues of $Q_f$.
\end{definition}

\begin{lemma}[Uniform coercivity estimates]\label{lem:uniform-coercivity}
    There exists a constant $c_0>0$, depending only on $f_0$, such that $m_f \geq 2c_0$ and $\kappa_f \geq 2c_0$ for any time $t$. Moreover, there exists a constant $\delta_0>0$, depending only on $f_0$, such that for any $\zeta=(m,n,S) \in B(\zeta_f, 2\delta_0)$, we have $m \geq c_0$ and the sum of the two smallest eigenvalues of $Q$ is bounded below by $c_0$, for any time $t$.
\end{lemma}

\begin{proof}
    Denote by $B_1 \subset \R^3$ the unit ball. By the Gaussian lower bound in Proposition \ref{prop:logarithmic-growth}, we have $\eta f \geq c$ on $B_1$ for some $c>0$. In particular, we have $m_f \geq c |B_1|$. For any unit vector $e$, we estimate by
    \begin{align*}
        e^T \cdot Q_f \cdot e &\, = \min_{b \in \R} \int \eta(v) (e \cdot v-b)^2 f(v) \dd v\\
        &\, \geq c \min_{b \in \R} \int_{B_1} (e \cdot v-b)^2 \dd v=c \int_{B_1} (e \cdot v)^2 \dd v.
    \end{align*}
    For the last identity, we expand the square and notice that the cross term has a vanishing integral by symmetry. The final lower bound is positive and independent of $e$ by symmetry. Therefore, we can choose $c_0>0$ such that $m_f \geq 2c_0$ and $Q_f \geq 2c_0 I$. In particular, we have $\kappa_f \geq 2c_0$. Now for any $\zeta=(m,n,S)$, write $\displaystyle Q=S-\frac{n \otimes n}{m}$. If $|\zeta-\zeta_f| \leq c_0$, then we have $m \geq c_0$. On this region, since $\zeta$ is bounded, the formula for $Q$ gives
    \begin{equation*}
        \|Q-Q_f\| \leq C |\zeta-\zeta_f|.
    \end{equation*}
    We choose $\delta_0>0$ such that $2\delta_0 \leq c_0$ and that $2C \delta_0 \leq c_0$. Then we have $Q \geq c_0 I$ on $B(\zeta_f, 2\delta_0)$. This completes the proof.
\end{proof}

\begin{definition}[Separation of configurations]\label{def:separation-configurations}
    The set of good configurations $\cG_N$ is defined by
    \begin{equation*}
        \cG_N=\{ V \in \R^{3N}: \overline \zeta \in B(\zeta_f, 2\delta_0) \}.
    \end{equation*}
    The set of bad exceptional configurations $\cB_N$ is defined by
    \begin{equation*}
        \cB_N=\{ V \in \R^{3N}: |\overline \zeta-\zeta_f| \geq \delta_0 \}.
    \end{equation*}
    Then by definition, we have $\R^{3N}=\cG_N \cup \cB_N$.
\end{definition}

The following lemma shows that the exceptional configurations $\cB_N$ have an exponential-in-$N$ probability under the tensorized density $f^{\otimes N}$.

\begin{lemma}[Large deviation principle]\label{lem:ldp}
    We have the following uniform-in-time large deviation estimate for $\cB_N$.
    \begin{equation*}
        f^{\otimes N}(\cB_N) \leq C e^{-cN}.
    \end{equation*}
\end{lemma}

\begin{proof}
    Under the tensorized law $f^{\otimes N}$, the vectors $\zeta(v_i)$ are independent with common mean $\zeta_f$. We also recall that $\zeta$ is bounded. Therefore, the result follows from standard Hoeffding's inequality.
\end{proof}

The next estimate shows that, if a probability density is supported where the reference measure has exponentially small mass, its relative entropy must be at least linear in the number of particles. This observation will absorb the coarse error on the configurations where the preceding coercivity estimate is unavailable.

\begin{proposition}[Entropy control of rare events]\label{prop:rare-event-entropy}
    Let $\nu$ be a probability density function and $B$ be a measurable set with $\nu(B)=p \in (0,1)$. For any probability density $\mu$, denote by $q=\mu(B)$, and we have
    \begin{equation}\label{eq:binary-entropy}
        H(\mu|\nu) \geq q \log \frac{q}{p}+(1-q) \log \frac{1-q}{1-p} \geq q \log \frac{1}{p}-\log 2.
    \end{equation}
    Moreover, if $\mu$ is supported in $B$, then we have
    \begin{equation}\label{eq:rare-support-entropy}
        H(\mu|\nu) \geq \log \frac{1}{\nu(B)}.
    \end{equation}
    In particular, assume that $B_N \subset \R^{3N}$ satisfies $f^{\otimes N}(B_N) \leq Ce^{-cN}$ for some constants $c,C>0$. Then for any probability density $G_N$ supported in $B_N$, we have
    \begin{equation*}
        G_N(B_N) \leq C_0 \left( H_N(G_N|f^{\otimes N})+\frac{1}{N} \right)
    \end{equation*}
    for some constant $C_0>0$ depending only on $c$ and $C$.
\end{proposition}

\begin{proof}
    Applying Jensen's inequality for the convex function $x \log x$ on $B$ and $B^c$, we get
    \begin{equation*}
        \int_B \mu \log \frac{\mu}{\nu} \geq q \log \frac{q}{p}, \quad \int_{B^c} \mu \log \frac{\mu}{\nu} \geq (1-q) \log \frac{1-q}{1-p}.
    \end{equation*}
    The first inequality in \eqref{eq:binary-entropy} comes from adding these two parts together. The second inequality is obtained by elementary inequalities $q \log q+(1-q) \log(1-q) \geq -\log 2$ and $-(1-q)\log(1-p) \geq 0$, while \eqref{eq:rare-support-entropy} is obtained by taking $q=1$. The last estimate comes from taking $\mu=G_N$ and $\nu=f^{\otimes N}$ and $B=B_N$ in \eqref{eq:binary-entropy}.
\end{proof}

Now we end this subsection with the following defect estimate for exceptional configurations.

\begin{lemma}[Defect estimate for exceptional configurations]\label{lem:exceptional-defect}
    For any $\varepsilon>0$ and any probability density $G_N$ supported in $E_{K,N} \cap \cB_N$, we have the defect estimate for the exceptional configurations:
    \begin{equation*}
        I_R[G_N] \leq \varepsilon \cD_N(G_N|f^{\otimes N})+C_\varepsilon \left( H_N(G_N|f^{\otimes N})+ \frac{1}{N} \right).
    \end{equation*}
    Here $I_R[G_N]$ is the small-velocity defect quantity $I_R$ with $F_N$ replaced by $G_N$.
\end{lemma}

\begin{proof}
    We start with the explicit formula of $I_R$ and use symmetry as in the first step of the proof of Proposition \ref{prop:tail-defect}.
    \begin{equation*}
        I_R[G_N]=-\frac{1}{N^2} \sum_{i<j} \int G_N (\nabla_{v_i}-\nabla_{v_j}) \log \frac{G_N}{f^{\otimes N}} \cdot T_R(v_i,v_j)-\frac{1}{N} \sum_{i=1}^N \int G_N \psi_R(v_i).
    \end{equation*}
    Recalling the definition of $T_R$ and applying the Cauchy--Schwarz inequality, the first term is bounded by
    \begin{equation*}
        \varepsilon \cD_N(G_N|f^{\otimes N})+\frac{C_\varepsilon}{N^2} \sum_{i<j} \int G_N \left( T_R(v_i,v_j) \cdot (\nabla \log f(v_i)-\nabla \log f(v_j)) \right).
    \end{equation*}
    By Lemma \ref{lem:pointwise-flux} and the energy support, we have
    \begin{equation*}
        \sum_{i<j} \int G_N \left( T_R(v_i,v_j) \cdot (\nabla \log f(v_i)-\nabla \log f(v_j)) \right) \leq C \int G_N \left( \sum_{i=1}^N \langle v_i \rangle^2 \right)^2 \leq C K^2 N^2.
    \end{equation*}
    Also, by Lemma \ref{lem:small-velocity-pointwise} and the energy support and the Cauchy--Schwarz inequality, we have
    \begin{equation*}
        -\frac{1}{N} \sum_{i=1}^N \int G_N \psi_R(v_i) \leq \frac{C}{N} \sum_{i=1}^N \int G_N \langle v_i \rangle \leq C \sqrt{K}.
    \end{equation*}
    Therefore, we conclude by a rough estimate
    \begin{equation*}
        I_R[G_N] \leq \varepsilon \cD_N(G_N|f^{\otimes N})+C_\varepsilon.
    \end{equation*}
    On the other hand, combining Proposition \ref{prop:rare-event-entropy} and Lemma \ref{lem:ldp} gives
    \begin{equation*}
        1 \leq C_0 \left( H_N(G_N|f^{\otimes N})+\frac{1}{N} \right).
    \end{equation*}
    Substituting this into the rough estimate completes the proof.
\end{proof}

\subsection{Defect estimates for good configurations}\label{subsec:good-configurations}

We now estimate the defect term for the good configurations. The starting point is an anisotropic coercivity estimate for the entropy dissipation functional.

Let $\eta(v)=\langle v \rangle^{-3}$ be the weight function. For any fixed configuration $V=(v_1, \cdots, v_N) \in \R^{3N}$, denote by $\eta_i=\eta(v_i)$ and
\begin{equation*}
    m= \frac{1}{N} \sum_{i=1}^N \eta_i.
\end{equation*}
For arbitrary vectors $p_1, \cdots, p_N \in \R^3$, write
\begin{equation*}
    \Gamma_N(p)=\frac{1}{N} \sum_{i<j} a(v_i-v_j):(p_i-p_j)^{\otimes 2}=\frac{1}{N} \sum_{i<j} \frac{|(v_i-v_j) \times (p_i-p_j)|^2}{|v_i-v_j|^3}.
\end{equation*}
This subsection is devoted to a lower bound for $\Gamma_N(p)$. A direct observation gives that $\Gamma_N(p)$ is blind to the constant part and $v_i$ part in $p_i$, so we must perform a projection first.

\begin{definition}[Projected vectors]\label{def:projected-vectors}
    Given any fixed configuration $V=(v_1, \cdots, v_N) \in \R^{3N}$, for any vectors $p_1, \cdots, p_N \in \R^3$, there exist a vector $\lambda$ and a scalar $\mu$, depending only on $V$ and linearly on $p_1, \cdots, p_N$, such that for the projected vectors
    \begin{equation*}
        p_i^\perp=p_i-\lambda-\mu v_i,
    \end{equation*}
    we have
    \begin{equation*}
        \sum_{i=1}^N \eta_i p_i^\perp=0, \quad \sum_{i=1}^N \eta_i v_i \cdot p_i^\perp=0.
    \end{equation*}
    The choice of $\lambda$ and $\mu$ is unique, and thus the projected vectors are uniquely well-defined.
\end{definition}

We also define $v_i^\perp$ in a similar way, but removing the second restriction. Indeed, one has the explicit formula
\begin{equation*}
    v_i^\perp=v_i-\frac{\sum \eta_j v_j}{\sum \eta_j}.
\end{equation*}
This corresponds to the relative velocity compared to a common weighted velocity center.

\begin{proposition}[Anisotropic coercivity]\label{prop:collision-coercivity}
    We have the following anisotropic coercivity estimate for $\Gamma_N(p)$.
    \begin{equation*}
        \Gamma_N(p) \geq \kappa \sum_{i=1}^N \eta_i |p_i^\perp|^2.
    \end{equation*}
    Here $\kappa$ is the sum of the two smallest eigenvalues of the positive semidefinite covariance matrix
    \begin{equation*}
        Q=\frac{1}{N} \sum_{i=1}^N \eta_i v_i^\perp \otimes v_i^\perp.
    \end{equation*}
\end{proposition}

\begin{proof}
    By definition of $v_i^\perp$ and $p_i^\perp$, it suffices to prove the lower bound in the case
    \begin{equation}\label{eq:zero-mean}
        \sum_{i=1}^N \eta_i v_i=0, \quad \sum_{i=1}^N \eta_i p_i=0, \quad \sum_{i=1}^N \eta_i v_i \cdot p_i=0.
    \end{equation}
    Using the elementary inequality $|v_i-v_j|^{-3} \geq \langle v_i \rangle^{-3} \langle v_j \rangle^{-3}=\eta_i \eta_j$, we have
    \begin{equation*}
        \Gamma_N(p) \geq \frac{1}{N} \sum_{i<j} \eta_i \eta_j |(v_i-v_j) \times (p_i-p_j)|^2.
    \end{equation*}
    By symmetry and definition of the cross product, the summation is equal to
    \begin{equation*}
        \frac{1}{2} \sum_{i,j=1}^N \eta_i \eta_j |v_i-v_j|^2 |p_i-p_j|^2-\frac{1}{2} \sum_{i,j=1}^N \eta_i \eta_j |(v_i-v_j) \cdot (p_i-p_j)|^2.
    \end{equation*}
    For the first term, we expand both squares to get
    \begin{equation*}
        \frac{1}{2} \sum_{i,j=1}^N \eta_i \eta_j \left( |v_i|^2+|v_j|^2-2v_i \cdot v_j \right) \left( |p_i|^2+|p_j|^2-2p_i \cdot p_j \right).
    \end{equation*}
    Now we expand the product of the two brackets. For the product of square terms, recalling the definition of $m$, it is equal to
    \begin{equation}\label{eq:product-square}
        Nm \sum_{i=1}^N \eta_i |v_i|^2 |p_i|^2+\left( \sum_{i=1}^N \eta_i |v_i|^2 \right) \left( \sum_{j=1}^N \eta_j |p_j|^2 \right)=Nm \sum_{i=1}^N \eta_i |v_i|^2 |p_i|^2+N^2 \tr P \cdot \tr Q,
    \end{equation}
    where $\displaystyle P=\frac{1}{N} \sum_{i=1}^N \eta_i p_i \otimes p_i$. The cross terms all vanish by \eqref{eq:zero-mean}. For the product of two inner products, it is equal to
    \begin{equation}\label{eq:product-inner-product}
        2 \left( \sum_{i=1}^N \eta_i v_i \otimes p_i \right) : \left( \sum_{j=1}^N \eta_j v_j \otimes p_j \right)=2N^2\|M\|_F^2,
    \end{equation}
    where $\displaystyle M=\frac{1}{N} \sum_{i=1}^N \eta_i v_i \otimes p_i$ and $\|\cdot\|_F$ denotes the Frobenius norm of a matrix. Combining \eqref{eq:product-square} and \eqref{eq:product-inner-product}, the first term is equal to
    \begin{equation}\label{eq:first-term}
        Nm \sum_{i=1}^N \eta_i |v_i|^2 |p_i|^2+N^2 \left( \tr P \cdot \tr Q+2\|M\|_F^2 \right).
    \end{equation}
    For the second term, we expand the inner product to get
    \begin{equation*}
        -\frac{1}{2} \sum_{i,j=1}^N \eta_i \eta_j |(v_i \cdot p_i+v_j \cdot p_j)-(v_i \cdot p_j+v_j \cdot p_i)|^2.
    \end{equation*}
    Now we expand the square. For the product of same-label inner products, recalling the definition of $m$, we have
    \begin{equation}\label{eq:product-same-label}
        -Nm \sum_{i=1}^N \eta_i |v_i \cdot p_i|^2-\left( \sum_{i=1}^N \eta_i v_i \cdot p_i \right)^2,
    \end{equation}
    where we use \eqref{eq:zero-mean} to find that the second part vanishes. The cross terms all vanish again by \eqref{eq:zero-mean}. For the product of different-label inner products, it is equal to
    \begin{equation}\label{eq:product-different-label}
        \begin{aligned}
            &\, -\left( \sum_{i=1}^N \eta_i v_i \otimes v_i \right):\left( \sum_{j=1}^N \eta_j p_j \otimes p_j \right)-\left( \sum_{i=1}^N \eta_i v_i \otimes p_i \right):\left( \sum_{j=1}^N \eta_j p_j \otimes v_j \right)\\
            =&\, -N^2 \tr(PQ)-N^2 \tr(M^2).
        \end{aligned}
    \end{equation}
    Combining \eqref{eq:product-same-label} and \eqref{eq:product-different-label}, the second term is equal to
    \begin{equation}\label{eq:second-term}
        -Nm \sum_{i=1}^N \eta_i |v_i \cdot p_i|^2-N^2 \left( \tr(PQ)+\tr(M^2) \right).
    \end{equation}
    A final combination of \eqref{eq:first-term} and \eqref{eq:second-term} shows that
    \begin{equation*}
        \Gamma_N(p) \geq m \sum_{i=1}^N \eta_i |v_i \times p_i|^2+N \left( \tr P \cdot \tr Q-\tr(PQ) \right)+N \left( 2\|M\|_F^2-\tr(M^2) \right).
    \end{equation*}
    All the three terms on the right-hand side are nonnegative. We only retain the second one. Notice that
    \begin{equation*}
        \tr P \cdot \tr Q-\tr(PQ)=\tr \left[ P \left( (\tr Q)I-Q \right) \right] \geq \kappa \tr P
    \end{equation*}
    by definition of $\kappa$. Therefore, we bound $\Gamma_N(p)$ below by $N\kappa \tr P$, which completes the proof.
\end{proof}

To make use of Proposition \ref{prop:collision-coercivity}, we need to apply it with
\begin{equation*}
    p_i=\nabla_{v_i} \log \frac{G_N}{f^{\otimes N}}.
\end{equation*}
Therefore, we need to single out the quantity involving the projected vectors $p_i^\perp$ as in Definition \ref{def:projected-vectors}. To this end, we define the projected test functions.

\begin{definition}[Projected test functions]\label{def:projected-test-functions}
    Denote by
    \begin{equation*}
        C_i=\frac{1}{N} \sum_{j=1}^N T_R(v_i,v_j)-J_R(v_i)
    \end{equation*}
    the test function in the defect term. There exist a vector $\tilde \lambda$ and a scalar $\tilde \mu$, depending only on $V$ and linearly on $C_1, \cdots, C_N$, such that for the projected test functions
    \begin{equation*}
        C_i^\parallel=\left( \tilde \lambda+\tilde \mu v_i \right) \eta_i, \quad C_i^\perp=C_i-C_i^\parallel,
    \end{equation*}
    we have
    \begin{equation*}
        \sum_{i=1}^N C_i^\perp=0, \quad \sum_{i=1}^N v_i \cdot C_i^\perp=0,
    \end{equation*}
    and also the orthogonal identity
    \begin{equation*}
        \sum_{i=1}^N p_i \cdot C_i^\perp=\sum_{i=1}^N p_i^\perp \cdot C_i^\perp=\sum_{i=1}^N p_i^\perp \cdot C_i.
    \end{equation*}
\end{definition}

For the good configurations, we give a first bound of the defect term using the decomposition of projected test functions.

\begin{lemma}[First bound]\label{lem:first-bound}
    For any $\varepsilon>0$ and any probability density $G_N$ supported in $E_{K,N} \cap \cG_N$, we have the defect estimate for the good configurations:
    \begin{equation*}
        I_R[G_N] \leq \varepsilon \cD_N(G_N|f^{\otimes N})+\frac{1}{N} \sum_{i=1}^N \int G_N \left( \nabla_{v_i} \cdot C_i^\parallel+C_i^\parallel \cdot \nabla \log f(v_i)+C_\varepsilon \eta_i^{-1} |C_i|^2 \right),
    \end{equation*}
    where $C_i$ is defined as in Definition \ref{def:projected-test-functions}.
\end{lemma}

\begin{proof}
    By Lemma \ref{lem:defect-term-rewriting} and Definition \ref{def:projected-test-functions}, we write
    \begin{align*}
        I_R[G_N]=&\, -\frac{1}{N} \sum_{i=1}^N \int G_N (p_i \cdot C_i)\\
        =&\, -\frac{1}{N} \sum_{i=1}^N \int G_N (p_i \cdot C_i^\parallel)-\frac{1}{N} \sum_{i=1}^N \int G_N (p_i \cdot C_i^\perp).
    \end{align*}
    The first term is equal to
    \begin{equation*}
        \frac{1}{N} \sum_{i=1}^N \int G_N \left( \nabla_{v_i} \cdot C_i^\parallel+C_i^\parallel \cdot \nabla \log f(v_i) \right)
    \end{equation*}
    using integration by parts directly. For the second term, we use the orthogonal identity and the Cauchy--Schwarz inequality to bound it by
    \begin{align*}
        -\frac{1}{N} \sum_{i=1}^N \int G_N (p_i \cdot C_i^\perp)&\, =-\frac{1}{N} \sum_{i=1}^N \int G_N (p_i^\perp \cdot C_i)\\
        &\, \leq \varepsilon \frac{c_0}{N} \sum_{i=1}^N \int G_N \eta_i |p_i^\perp|^2+\frac{C_\varepsilon}{N} \sum_{i=1}^N \int G_N \eta_i^{-1} |C_i|^2.
    \end{align*}
    Finally, we apply the anisotropic coercivity estimate in Proposition \ref{prop:collision-coercivity} to the first square. Since $G_N$ is supported in $\cG_N$, and by definition $\kappa \geq c_0$ in $\cG_N$, we have
    \begin{equation*}
        \frac{c_0}{N} \sum_{i=1}^N \int G_N \eta_i |p_i^\perp|^2 \leq \cD_N (G_N|f^{\otimes N}).
    \end{equation*}
    This completes the proof.
\end{proof}

The remaining task is to estimate the integral term in Lemma \ref{lem:first-bound}. We first give an estimate for the last square term.

\begin{lemma}[Law of large numbers]\label{lem:law-of-large-numbers}
    For any probability density $G_N$ supported in $E_{K,N}$, we have the following law of large numbers estimate:
    \begin{equation*}
        \frac{1}{N} \sum_{i=1}^N \int G_N \eta_i^{-1} |C_i|^2 \leq C_0 R \left( H_N(G_N|f^{\otimes N})+\frac{1}{N} \right).
    \end{equation*}
\end{lemma}

\begin{proof}
    Since $G_N$ is supported in $E_{K,N}$, the integral is unchanged under an extra multiplication with $\1_{E_{K,N}}$ on the integrand. Applying the Donsker--Varadhan variational inequality, we have, for any $\theta>0$,
    \begin{equation*}
        \int G_N \frac{1}{N} \sum_{i=1}^N \eta_i^{-1} |C_i|^2 \1_{E_{K,N}} \leq \theta R H_N(G_N|f^{\otimes N})+\frac{\theta R}{N} \log \int f^{\otimes N} \exp \left( \frac{1}{\theta R} \sum_{i=1}^N \langle v_i \rangle^3 |C_i|^2 \1_{E_{K,N}} \right).
    \end{equation*}
    It suffices to estimate the partition function. By definition, we notice that $C_i=0$ if $\langle v_i \rangle \geq 2R$. By Jensen's inequality, we get
    \begin{align*}
        \exp \left( \frac{1}{\theta R} \sum_{i=1}^N \langle v_i \rangle^3 |C_i|^2 \1_{E_{K,N}} \right)=&\, \exp \left( \sum_{i=1}^N \frac{\langle v_i \rangle^2}{\cE_N} \frac{\langle v_i \rangle \cE_N}{\theta R} |C_i|^2 \1_{E_{K,N}} \right)\\
        \leq &\, \sum_{i=1}^N \frac{\langle v_i \rangle^2}{\cE_N} \exp \left( \frac{\langle v_i \rangle \cE_N}{\theta R} |C_i|^2 \1_{E_{K,N}} \right)\\
        \leq &\, \frac{1}{N} \sum_{i=1}^N \langle v_i \rangle^2 \exp \left( CN\theta^{-1}|C_i|^2 \1_{E_{K,N}} \right),
    \end{align*}
    where we use $\cE_N \geq N$ in the last step. By symmetry, the partition function is bounded by
    \begin{equation*}
        \int f^{\otimes N} \langle v_1 \rangle^2 \exp \left( CN\theta^{-1} |C_1|^2 \1_{E_{K,N}} \right).
    \end{equation*}
    For simplicity, we fix $v_1$ and let $v_2, \ldots, v_N$ be i.i.d. random variables with common law $f$. Denote by
    \begin{equation*}
        X_j=T_R(v_1,v_j)-J_R(v_1).
    \end{equation*}
    By definition and Lemma \ref{lem:pointwise-flux} and Lemma \ref{lem:small-velocity-pointwise}, we have
    \begin{equation*}
        \E X_j=0, \quad \E |X_j|^k \leq C_0^k \E \langle v_j \rangle^{2k} \leq k! C_0^k.
    \end{equation*}
    By Taylor's expansion, we compute
    \begin{equation*}
        \E \exp \left( C (N\theta)^{-1} \left| \sum_{j \neq 1} X_j \right|^2 \1_{E_{K,N}} \right)=1+\sum_{k=1}^\infty \frac{C^k}{(N\theta)^k k!} \E \left| \sum_{j \neq 1} X_j \right|^{2k} \1_{E_{K,N}}.
    \end{equation*}
    The summation is controlled by splitting into two cases $1 \leq k \leq N$ and $k>N$. For the first case, we first drop the indicator function $\1_{E_{{K,N}}}$ trivially and expand the $2k$ square. Since $\E X_j=0$, each term of the summand would vanish if one of the indices $j$ appears exactly once. Therefore, we only need to estimate those terms containing $\ell$ indices with $1 \leq \ell \leq k$, each appearing $q_a$ times with $q_a \geq 2$ and $\displaystyle \sum_{a=1}^\ell q_a=2k$. Using $\E |X_j|^k \leq k! C_0^k$, we compute
    \begin{align*}
        \E \left| \sum_{j \neq 1} X_j \right|^{2k} \1_{E_{K,N}} \leq &\, \sum_{\ell=1}^k \binom{N-1}{\ell} \sum_{\substack{q_1+\cdots+q_\ell=2k \\ q_a \geq 2}} \frac{(2k)!}{q_1! \cdots q_\ell!} \prod_{a=1}^\ell \E |X|^{q_a}\\
        \leq &\, (2k)! C_0^{2k} \sum_{\ell=1}^k \binom{N-1}{\ell} \binom{2k-\ell-1}{\ell-1} \leq k C_0^{2k} N^k \frac{(2k)!}{k!}.
    \end{align*}
    Therefore, we have the control on the first case
    \begin{equation*}
        \sum_{k=1}^N \frac{C^k}{(N\theta)^k k!} \E \left| \sum_{j \neq 1} X_j \right|^{2k} \1_{E_{K,N}} \leq \sum_{k=1}^N k(C_0 \theta^{-1})^k \binom{2k}{k} \leq C_0
    \end{equation*}
    as long as we choose $\theta \geq 8C_0$. As for the second case, we use the energy restriction in $E_{K,N}$ instead of the zero-expectation condition to have a crude bound. By Lemma \ref{lem:pointwise-flux} and Lemma \ref{lem:small-velocity-pointwise}, we write
    \begin{equation*}
        \left| \sum_{j \neq 1} X_j \right| \leq C_0 \sum_{j=1}^N \langle v_j \rangle^2 \leq C_0 N
    \end{equation*}
    in $E_{K,N}$. Therefore, we have the control on the second case
    \begin{equation*}
        \sum_{k>N} \frac{C^k}{(N\theta)^k k!} \E \left| \sum_{j \neq 1} X_j \right|^{2k} \1_{E_{K,N}} \leq \sum_{k>N} \frac{(C_0 N \theta^{-1})^k}{k!} \leq C_0
    \end{equation*}
    as long as we choose $\theta \geq 8C_0$. In conclusion, we choose $\theta=8C_0$ and get
    \begin{equation*}
        \E \exp \left( C (N\theta)^{-1} \left| \sum_{j \neq 1} X_j \right|^2 \1_{E_{K,N}} \right) \leq C_0.
    \end{equation*}
    Since $|C_1| \leq N^{-1} (|\sum_{j \neq 1} X_j|+C_0)$, the partition function is thus estimated by
    \begin{align*}
        \int f^{\otimes N} \langle v_1 \rangle^2 \exp \left( CN \theta^{-1} |C_1|^2 \1_{E_{K,N}} \right) \leq &\, e^{C_0} \int f^{\otimes N} \langle v_1 \rangle^2 \exp \left( C(N\theta)^{-1} \left| \sum_{j \neq 1} X_j \right|^2 \1_{E_{K,N}} \right)\\
        \leq &\, C_0 e^{C_0} \int \langle v_1 \rangle^2 f \leq C_0.
    \end{align*}
    Substituting this back into the first estimate in this proof gives the desired result.
\end{proof}

Now we are left to deal with the first two terms in the integral term in Lemma \ref{lem:first-bound}.

\begin{lemma}[Projected defect estimates]\label{lem:projected-defect-estimates}
    For any probability density $G_N$ supported in $E_{K,N} \cap \cG_N$, we have the following projected defect estimates:
    \begin{equation*}
        \frac{1}{N} \sum_{i=1}^N \int G_N \left( \nabla_{v_i} \cdot C_i^\parallel+C_i^\parallel \cdot \nabla \log f(v_i) \right) \leq C_0 \left( H_N(G_N|f^{\otimes N})+\frac{1}{N} \right),
    \end{equation*}
    where the projected test function $C_i^\parallel$ is defined as in Definition \ref{def:projected-test-functions}.
\end{lemma}

\begin{proof}
    We first derive the explicit formula for $C_i^\parallel$, particularly the coefficients $\tilde \lambda$ and $\tilde \mu$ in Definition \ref{def:projected-test-functions}. Using the two linear combination identities, we write
    \begin{equation*}
        \frac{1}{N} \sum_{i=1}^N C_i=\frac{1}{N} \sum_{i=1}^N C_i^\parallel=\frac{\tilde \lambda}{N} \sum_{i=1}^N \eta_i+\frac{\tilde \mu}{N} \sum_{i=1}^N v_i \eta_i=\tilde \lambda \overline m+\tilde \mu \overline n.
    \end{equation*}
    Similarly, we write
    \begin{equation*}
        \frac{1}{N} \sum_{i=1}^N v_i \cdot C_i=\tilde \lambda \cdot \overline n+\tilde \mu (\tr \overline S).
    \end{equation*}
    Using the explicit formula of $C_i$, we compute the two quantities in the left-hand side as
    \begin{equation*}
        \frac{1}{N} \sum_{i=1}^N C_i=-\frac{1}{N} \sum_{i=1}^N J_R(v_i) \triangleq -\overline J_R, \quad \frac{1}{N} \sum_{i=1}^N v_i \cdot C_i=-\frac{1}{N} \sum_{i=1}^N v_i \cdot J_R(v_i) \triangleq -\overline K_R,
    \end{equation*}
    where we define $K_R(v)=v \cdot J_R(v)$ and use that $T_R(v,w)$ is antisymmetric and that $(v-w) \cdot T_R(v,w)=0$. Solving the linear equations gives
    \begin{equation*}
        \tilde \mu=\frac{\overline K_R \overline m-\overline J_R \cdot \overline n}{|\overline n|^2-\overline m (\tr \overline S)}, \quad \tilde \lambda=-\frac{\overline J_R}{\overline m}-\tilde \mu \frac{\overline n}{\overline m}.
    \end{equation*}
    Therefore, $C_i^\parallel=\eta_i \left( \tilde \lambda+\tilde \mu v_i \right)$ has no pairwise interaction term, compared with the original test function $C_i$. This suggests us write the projected defect terms into summation of empirical averages of one-particle observables with zero expectation under $f$ and apply the law of large numbers estimates. We have
    \begin{align*}
        &\, \nabla_{v_i} \cdot C_i^\parallel+C_i^\parallel \cdot \nabla \log f(v_i) \\
        =&\, \left( \nabla \eta(v_i)+\eta(v_i) \nabla \log f(v_i) \right) \cdot \tilde \lambda+\left( \nabla \cdot (v\eta)(v_i)+\eta(v_i) v_i \cdot \nabla \log f(v_i) \right) \tilde \mu\\
        &\, +\eta(v_i) \left( \nabla_{v_i} \cdot \tilde \lambda+v_i \cdot \nabla_{v_i} \tilde \mu \right).
    \end{align*}
    For the first part, we set $\phi(v)=\nabla \eta(v)+\eta(v) \nabla \log f(v)$. Then we have
    \begin{equation*}
        \int \phi(v) f(v) \dd v=0, \quad \|\phi\|_{L^\infty} \leq C_0
    \end{equation*}
    by definition of $\eta$ and the logarithmic gradient estimate. Also, for any good configuration, we have $\overline m \geq c_0$ and $|\overline n|^2-\overline m (\tr \overline S) \leq -c_0$. By definition, we also have $|\overline m|+|\overline n| \leq C$. Therefore, for good configurations we have
    \begin{equation*}
        |\tilde \mu| \leq C(|\overline J_R|+|\overline K_R|), \quad |\tilde \lambda| \leq C(|\overline J_R|+|\overline K_R|).
    \end{equation*}
    The first part is thus bounded by
    \begin{align*}
        \int G_N \left( \frac{1}{N} \sum_{i=1}^N \phi(v_i) \right) \cdot \tilde \lambda \leq C_0 \int G_N \left[ \left| \frac{1}{N} \sum_{i=1}^N \phi(v_i) \right|^2+\left| \frac{1}{N} \sum_{i=1}^N J_R(v_i) \right|^2+\left| \frac{1}{N} \sum_{i=1}^N K_R(v_i) \right|^2 \right]
    \end{align*}
    using the Cauchy--Schwarz inequality. The second part follows identically. We set $\psi(v)=\nabla \cdot (v\eta)(v)+\eta(v) v \cdot \nabla \log f(v)$ with
    \begin{equation*}
        \int \psi(v) f(v) \dd v=0, \quad \|\psi\|_{L^\infty} \leq C_0.
    \end{equation*}
    The second part is bounded by
    \begin{equation*}
        \int G_N \left( \frac{1}{N} \sum_{i=1}^N \psi(v_i) \right) \cdot \tilde \mu \leq C_0 \int G_N \left[ \left| \frac{1}{N} \sum_{i=1}^N \psi(v_i) \right|^2+\left| \frac{1}{N} \sum_{i=1}^N J_R(v_i) \right|^2+\left| \frac{1}{N} \sum_{i=1}^N K_R(v_i) \right|^2 \right]
    \end{equation*}
    using the Cauchy--Schwarz inequality. Applying \cite[Theorem 3]{jabin2018quantitative} to all the six terms and noticing that all the one-particle functions are uniformly bounded by $C_0$, we control their contribution by
    \begin{equation*}
        C_0 \left( H_N(G_N|f^{\otimes N})+\frac{1}{N} \right).
    \end{equation*}
    As for the last remaining derivative part, we will find it automatically be $O(1/N)$. Indeed, using the empirical average structure, we compute the explicit derivative $\nabla_{v_i} \tilde \mu$ as
    \begin{align*}
        \nabla_{v_i} \tilde \mu=&\, \frac{1}{|\overline n|^2-\overline m (\tr \overline S)} \frac{1}{N} \left( \overline m \nabla K_R(v_i)+\overline K_R \nabla \eta(v_i)-\overline n \cdot \nabla J_R(v_i)-\overline J_R \cdot \nabla (v\eta) (v_i) \right)\\
        -&\, \frac{\overline K_R \overline m-\overline J_R \cdot \overline n}{(|\overline n|^2-\overline m (\tr \overline S))^2} \frac{1}{N} \left( 2\overline n \cdot \nabla (v\eta) (v_i)-(\tr \overline S) \nabla \eta(v_i)-\overline m \nabla (|v|^2 \eta) (v_i) \right).
    \end{align*}
    Recall that $|\overline m|+|\overline n|+|\tr \overline S| \leq C$ and that $|\overline n|^2-\overline m (\tr \overline S) \leq -c_0$ on good configurations. The $J_R$ and $K_R$ terms, together with their derivatives, are estimated in Lemma \ref{lem:small-velocity-pointwise}. Combining these estimates gives
    \begin{equation*}
        |\nabla_{v_i} \tilde \mu| \leq \frac{C_0}{N} \langle v_i \rangle
    \end{equation*}
    on good configurations. A similar computation gives
    \begin{equation*}
        |\nabla_{v_i} \tilde \lambda| \leq \frac{C_0}{N} \langle v_i \rangle
    \end{equation*}
    on good configurations. Therefore, the last part
    \begin{equation*}
        \eta(v_i) \left( \nabla_{v_i} \cdot \tilde \lambda+v_i \cdot \nabla_{v_i} \tilde \mu \right)
    \end{equation*}
    has a pointwise upper bound of $C_0/N$ on good configurations. Since $G_N$ is supported in $\cG_N$, the corresponding integral is thus bounded by $C_0/N$. This completes the proof.
\end{proof}

In conclusion, we have the following defect estimate for good configurations.

\begin{lemma}[Defect estimate for good configurations]\label{lem:defect-estimate-good}
    For any $\varepsilon>0$ and any probability density $G_N$ supported in $E_{K,N} \cap \cG_N$, we have the defect estimate for the good configurations:
    \begin{equation*}
        I_R[G_N] \leq \varepsilon \cD_N(G_N|f^{\otimes N})+ C_\varepsilon R \left( H_N(G_N|f^{\otimes N}) +\frac{1}{N} \right).
    \end{equation*}
\end{lemma}

\begin{proof}
    Combining Lemma \ref{lem:first-bound} with Lemma \ref{lem:law-of-large-numbers} and Lemma \ref{lem:projected-defect-estimates}, and the result follows.
\end{proof}

\subsection{Completion of defect estimate}\label{subsec:ims-closure}

To end this section, we now complete the defect estimate in Proposition \ref{prop:defect-estimate}. We combine the good and exceptional configuration estimates by a smooth IMS partition.

\begin{proof}[Proof of Proposition \ref{prop:defect-estimate}]
    We introduce a smooth partition of the configuration space so that we can apply the good and exceptional configuration estimates respectively. Choose a smooth function
    \begin{equation*}
        \vartheta:\R \times \R^3 \times \R^6 \to \left[ 0,\frac{\pi}{2} \right]
    \end{equation*}
    such that $\vartheta(\zeta)=0$ for any $\zeta \in \overline B(\zeta_f,\delta_0)$ and that $\vartheta(\zeta)=\pi/2$ for any $\zeta \in B(\zeta_f, 2\delta_0)^c$, where $\zeta_f$ is defined in Definition \ref{def:macroscopic-quantities} and $\delta_0$ is chosen in Lemma \ref{lem:uniform-coercivity}. Define the smooth partition by
    \begin{equation*}
        \rho_0(V)=\cos \vartheta(\overline \zeta), \quad \rho_1(V)=\sin \vartheta(\overline \zeta), \quad \rho_0^2+\rho_1^2=1.
    \end{equation*}
    Then by our definition of good and exceptional configurations, we have $\supp \rho_0 \subset \cG_N$ and $\supp \rho_1 \subset \cB_N$. Since $\zeta \in C_b^2(\R^3)$ and $\vartheta$ is smooth, we have
    \begin{equation*}
        |(\nabla_{v_i}-\nabla_{v_j}) \rho_a| \leq \frac{C}{N}\min (|v_i-v_j|, 1)
    \end{equation*}
    for $a=0,1$, and thus
    \begin{equation}\label{eq:partition-estimate}
        \sum_{a=0}^1 \frac{1}{N} \sum_{i<j} a(v_i-v_j): \left( (\nabla_{v_i}-\nabla_{v_j}) \rho_a \right)^{\otimes 2} \leq \frac{C}{N}.
    \end{equation}
    Now we construct the conditional probability densities on the two configuration sets. We define the partition functions and conditional probability densities as
    \begin{equation*}
        Z_N^{(a)}=\int \rho_a^2 F_N, \quad F_N^{(a)}=\frac{1}{Z_N^{(a)}} \rho_a^2 F_N.
    \end{equation*}
    Then $F_N^{(0)}$ is supported in $E_{K,N} \cap \cG_N$ and $F_N^{(1)}$ is supported in $E_{K,N} \cap \cB_N$. We apply this partition to the small-velocity defect quantity in Proposition \ref{prop:defect-estimate} and apply Lemma \ref{lem:defect-estimate-good} and Lemma \ref{lem:exceptional-defect} to get
    \begin{align*}
        I_R &\, =\sum_{a=0}^1 Z_N^{(a)} I_R[F_N^{(a)}]\\
        &\, \leq \frac{1}{2} \sum_{a=0}^1 Z_N^{(a)} \cD_N(F_N^{(a)}|f^{\otimes N})+C_0 R \left( \sum_{a=0}^1 Z_N^{(a)} H_N(F_N^{(a)}|f^{\otimes N})+\frac{1}{N} \right).
    \end{align*}
    We then combine the two summations using the explicit formulas. For the relative entropy, we have
    \begin{align*}
        \sum_{a=0}^1 Z_N^{(a)} H_N(F_N^{(a)}|f^{\otimes N})=&\, \sum_{a=0}^1 \frac{1}{N} \int \rho_a^2 F_N \log \frac{\rho_a^2 F_N}{f^{\otimes N}}-\sum_{a=0}^1 \frac{1}{N} \int \rho_a^2 F_N \log Z_N^{(a)}\\
        =&\, H_N(F_N|f^{\otimes N})+\frac{1}{N} \int F_N \sum_{a=0}^1 \rho_a^2 \log \rho_a^2-\frac{1}{N} \sum_{a=0}^1 Z_N^{(a)} \log Z_N^{(a)}\\
        \leq &\, H_N(F_N|f^{\otimes N})+\frac{C}{N},
    \end{align*}
    where in the last step we use the elementary inequality $-\log 2 \leq x \log x+y \log y \leq 0$ for any nonnegative $x,y$ with $x+y=1$. For the entropy dissipation functional, we have
    \begin{align*}
        \sum_{a=0}^1 Z_N^{(a)} \cD_N(F_N^{(a)}|f^{\otimes N})=\sum_{a=0}^1 \frac{1}{N^2} \sum_{i<j} \int F_N \left[ \rho_a^2 a(v_i-v_j): \left( (\nabla_{v_i}-\nabla_{v_j}) \log \frac{\rho_a^2 F_N}{f^{\otimes N}} \right)^{\otimes 2} \right]\\
        =\cD_N(F_N|f^{\otimes N})+\frac{1}{N^2} \sum_{i<j} \int F_N \sum_{a=0}^1 \rho_a^2 a(v_i-v_j): \left( (\nabla_{v_i}-\nabla_{v_j}) \log \rho_a^2 \right)^{\otimes 2}.
    \end{align*}
    Here the cross term vanishes exactly thanks to our construction of partition and the quadratic structure of $\cD_N$. In fact, the cross term takes the form
    \begin{align*}
        \sum_{a=0}^1 \int F_N \rho_a^2 a(v_i-v_j):&\, (\nabla_{v_i}-\nabla_{v_j}) \log \rho_a^2 \otimes (\nabla_{v_i}-\nabla_{v_j}) \log \frac{F_N}{f^{\otimes N}}\\
        =&\, \int F_N a(v_i-v_j):(\nabla_{v_i}-\nabla_{v_j}) \log \frac{F_N}{f^{\otimes N}} \otimes (\nabla_{v_i}-\nabla_{v_j}) \sum_{a=0}^1 \rho_a^2=0,
    \end{align*}
    since $\rho_0^2+\rho_1^2=1$. Recalling the estimate \eqref{eq:partition-estimate}, we conclude by
    \begin{equation*}
        \sum_{a=0}^1 Z_N^{(a)} \cD_N(F_N^{(a)}|f^{\otimes N}) \leq \cD_N(F_N|f^{\otimes N})+\frac{C}{N^2}.
    \end{equation*}
    Combining these two bounds gives the small-velocity defect estimate
    \begin{equation*}
        I_R \leq \frac{1}{2} \cD_N(F_N|f^{\otimes N})+C_0 R \left( H_N(F_N|f^{\otimes N})+\frac{1}{N} \right).
    \end{equation*}
    The proof is completed by combining this estimate with Proposition \ref{prop:tail-defect}, where we choose $\varepsilon=1/2$.
\end{proof}

\section{Uniform-in-time propagation of chaos}\label{sec:uniform-in-time}

In this section, we prove the uniform-in-time propagation of chaos result in Theorem \ref{thm:uniform-in-time-propagation-of-chaos}. The basic idea is to interpolate Theorem \ref{thm:finite-time-relative-entropy} with a relaxation-to-equilibrium estimate by comparing with the Maxwellian equilibrium.

Denote by $M(v)=(2\pi)^{-3/2} e^{-|v|^2/2}$ the Gaussian density function with the same mass, momentum and kinetic energy as $f_0$ as before. As in the proof of Lemma \ref{lem:high-energy-entropy}, we have the following contraction of relative entropy:
\begin{equation*}
    H_N(F_N(t)|M^{\otimes N}) \leq H_N(F_N(s)|M^{\otimes N})
\end{equation*}
for any $s \leq t$. The following lemma gives the comparison estimate for $H_N(F_N|f^{\otimes N})$ between time $s$ and time $t$ using the R\'enyi divergence.

\begin{lemma}[R\'enyi divergence]\label{lem:renyi-divergence}
    Under Assumption \ref{ass:initial-density}, there exist constants $\lambda,\mu>0$ depending only on the initial bounds $H_0, I_0, L_0, L_1$, such that for the R\'enyi divergences
    \begin{equation*}
        R_+(t)=\frac{1}{\mu} \log \int f_t^{1+\mu} M^{-\mu} \dd v, \quad R_-(t)=\frac{1}{\lambda} \log \int M^{1+\lambda} f_t^{-\lambda} \dd v,
    \end{equation*}
    and any $s \leq t$, we have
    \begin{equation*}
        H_N(F_N(t)|f_t^{\otimes N}) \leq \left( 1+\frac{1}{\lambda} \right) \left( 1+\frac{1}{\mu} \right) H_N(F_N(s)|f_s^{\otimes N})+\left( 1+\frac{1}{\lambda} \right) R_+(s)+R_-(t).
    \end{equation*}
    Moreover, there exist constants $C,\vartheta>0$ depending only on the initial bounds $H_0, I_0, L_0, L_1$, such that
    \begin{equation*}
        R_+(t)+R_-(t) \leq C \|f_t-M\|_{L^1}^\vartheta.
    \end{equation*}
\end{lemma}

\begin{proof}
    We start with the change of reference estimate for relative entropy at time $s$.
    \begin{equation*}
        H_N(F_N(s)|M^{\otimes N})=H_N(F_N(s)|f_s^{\otimes N})+\frac{1}{N} \int F_N(s) \log \frac{f_s^{\otimes N}}{M^{\otimes N}} \dd V.
    \end{equation*}
    Applying the Donsker--Varadhan variational inequality to the last integral with reference measure $f_s^{\otimes N}$ and parameter $\mu$, we obtain
    \begin{align*}
        \frac{1}{N} \int F_N(s) \log \frac{f_s^{\otimes N}}{M^{\otimes N}} \dd V \leq \frac{1}{\mu} H_N(F_N(s)|f_s^{\otimes N})+\frac{1}{N \mu} \log \int f_s^{\otimes N} \left( \frac{f_s^{\otimes N}}{M^{\otimes N}} \right)^\mu \dd V.
    \end{align*}
    The last term is equal to $R_+(s)$ by a direct computation. The change of reference estimate at time $t$ follows similarly, with reference measure $M^{\otimes N}$ and parameter $\lambda$.
    \begin{align*}
        H_N(F_N(t)|f_t^{\otimes N}) &\, =H_N(F_N(t)|M^{\otimes N})+\frac{1}{N} \int F_N(t) \log \frac{M^{\otimes N}}{f_t^{\otimes N}} \dd V\\
        &\, \leq \left( 1+\frac{1}{\lambda} \right) H_N(F_N(t)|M^{\otimes N})+R_-(t).
    \end{align*}
    Applying the contraction of relative entropy between time $s$ and time $t$ proves the first comparison estimate of relative entropy. We next estimate the R\'enyi divergences. The starting point is the following identity:
    \begin{equation*}
        I_+=\int f_t^{1+\mu} M^{-\mu} \dd v=1+\int (f_t^{1+\mu} M^{-\mu}-M) \dd v.
    \end{equation*}
    We divide the integration domain into two parts $|v| \leq R$ and $|v| \geq R$ for some $R>0$ to be determined. By Proposition \ref{prop:logarithmic-growth}, we have
    \begin{equation*}
        c_0 e^{-C_0 |v|^2} \leq f_t(v) \leq C_0 e^{-c_0 |v|^2}.
    \end{equation*}
    We choose $\mu,\lambda>0$ such that $(1+\mu)c_0-\mu/2>0$ and $(1+\lambda)/2-\lambda C_0>0$. This implies
    \begin{equation*}
        f_t^{1+\mu} M^{-\mu}+M^{1+\lambda} f_t^{-\lambda} \leq Ce^{-c|v|^2}.
    \end{equation*}
    Therefore, the contribution in $|v| \geq R$ is bounded by
    \begin{equation*}
        \left| \int_{|v| \geq R} (f_t^{1+\mu} M^{-\mu}-M) \dd v \right| \leq \int_{|v| \geq R} Ce^{-c |v|^2} \dd v \leq C e^{-cR^2}.
    \end{equation*}
    For the contribution in $|v| \leq R$, by the mean-value theorem, we have
    \begin{equation*}
        \left| f_t^{1+\mu} M^{-\mu}-M \right| \leq (1+\mu) M^{-\mu} \max(f_t,M)^\mu |f_t-M| \leq C e^{CR^2} |f_t-M|.
    \end{equation*}
    Therefore, we conclude by
    \begin{equation*}
        |I_+-1| \leq C e^{C R^2} \|f_t-M\|_{L^1}+C e^{-c R^2}.
    \end{equation*}
    If $\|f_t-M\|_{L^1} \geq 1/2$, then we choose $R=1$ and $\vartheta=1$. If $\|f_t-M\|_{L^1} \leq 1/2$, we choose $R^2=-(C+c)^{-1} \log \|f_t-M\|_{L^1}$ and $\vartheta=c/(C+c)$. Both choices give
    \begin{equation*}
        R_+(t) \leq C \log I_+ \leq C |I_+-1| \leq C \|f_t-M\|_{L^1}^\vartheta.
    \end{equation*}
    The estimate of $R_-(t)$ follows similarly. This completes the proof.
\end{proof}

We now estimate the R\'enyi divergences explicitly and give a precise comparison estimate for the relative entropy.

\begin{lemma}[Comparison of relative entropy]\label{lem:comparison-relative-entropy}
    Under Assumption \ref{ass:initial-density}, there exist constants $c,C>0$ depending only on the initial bounds $H_0, I_0, L_0, L_1$, such that
    \begin{equation*}
        H_N(F_N(t)|f_t^{\otimes N}) \leq C H_N(F_N(s)|f_s^{\otimes N})+Ce^{-c s^{2/5}}
    \end{equation*}
    for any $s \leq t$.
\end{lemma}

\begin{proof}
    By Lemma \ref{lem:renyi-divergence}, it suffices to estimate the relaxation-to-equilibrium rate $\|f_t-M\|_{L^1}$. Moreover, by the Csisz\'ar--Kullback--Pinsker inequality, we only need to prove an exponential upper bound for $H(f_t|M)$. The entropy dissipation formula takes the form
    \begin{align*}
        \frac{\dd}{\dd t} H(f_t|M)=&\, -\cD(f_t|M)\\
        =&\, -\frac{1}{2} \iint a(v-w): \left( \nabla \log \frac{f_t}{M} (v)-\nabla \log \frac{f_t}{M} (w) \right)^{\otimes 2} f_t(v) f_t(w) \dd v \dd w.
    \end{align*}
    By \cite[Corollary 2.1]{carrapatoso2017estimates} and the Gaussian bounds in Proposition \ref{prop:logarithmic-growth}, for any $R>0$, we have
    \begin{align*}
        \cD(f_t|M) \geq &\, c R^{-3} \left( H(f_t|M)-\int_{\langle v \rangle \geq R} f_t \log f_t-C \int_{\langle v \rangle \geq R} \langle v \rangle^2 f_t-C \int_{\langle v \rangle \geq R} M \right)\\
        \geq &\, cR^{-3} H(f_t|M)-CR^{-3} e^{-cR^2}.
    \end{align*}
    Substituting this lower bound into the entropy dissipation formula and integrating in $t$, we get
    \begin{equation*}
        g'(t) \leq -cR^{-3} g(t)+CR^{-3} e^{-cR^2}, \text{ where } g(t)=H(f_t|M).
    \end{equation*}
    By Gr\"onwall's inequality, the relative entropy is bounded by
    \begin{equation*}
        H(f_t|M) \leq C e^{-cR^{-3} t}+C e^{-cR^2}.
    \end{equation*}
    We choose $R=t^{1/5}$ for $t \geq 1$. This implies
    \begin{equation*}
        \|f_t-M\|_{L^1} \leq \sqrt{2H(f_t|M)} \leq Ce^{-ct^{2/5}}.
    \end{equation*}
    The same bound thus holds for $R_+(t)$ and $R_-(t)$. This completes the proof since $s \leq t$.
\end{proof}

Now we complete the proof of Theorem \ref{thm:uniform-in-time-propagation-of-chaos} immediately.

\begin{proof}[Proof of Theorem \ref{thm:uniform-in-time-propagation-of-chaos}]
    We choose $s=(2C)^{-1} (\log N)^{1/2}$ where $C$ is the constant in Theorem \ref{thm:finite-time-relative-entropy}. For the short-time estimate with $0 \leq t \leq s$, we apply Theorem \ref{thm:finite-time-relative-entropy} to get
    \begin{equation*}
        \sup_{0 \leq t \leq s} H_N(F_N(t)|f_t^{\otimes N}) \leq \frac{C}{N} e^{Cs \sqrt{\log N}} \leq CN^{-1/2}.
    \end{equation*}
    For the long-time estimate with $t \geq s$, we apply Lemma \ref{lem:comparison-relative-entropy} to get
    \begin{align*}
        \sup_{t \geq s} H_N(F_N(t)|f_t^{\otimes N}) \leq C H_N(F_N(s)|f_s^{\otimes N})+Ce^{-cs^{2/5}} \leq Ce^{-c(\log N)^{1/5}}.
    \end{align*}
    Combining the two estimates together proves the uniform-in-time relative entropy estimate. The $L^1$ estimate follows by superadditivity and the Csisz\'ar--Kullback--Pinsker inequality as in Corollary \ref{cor:quantitative-propagation-of-chaos}.
\end{proof}

\subsection*{Acknowledgements}

The authors would like to thank Jos\'e Antonio Carrillo, Shuchen Guo, Pierre-Emmanuel Jabin, and Chenguang Liu for the fruitful discussions during our earlier collaborations on related works. This paper has benefited from the ideas and suggestions that emerged from our discussions.

\subsection*{AI disclosure}

We began this project in December 2025 to extend the relative entropy method to Kac's program for the Landau equation with Coulomb interactions. Our earlier work \cite{carrillo2025relative} with José Antonio Carrillo, Shuchen Guo and Pierre-Emmanuel Jabin, together with our subsequent work with Chenguang Liu \cite{feng2026uniform}, had developed the relative entropy framework and pointwise logarithmic derivative estimates for Maxwellian molecules. To control the defect term in the evolution of the relative entropy, we wanted to make use of the entropy dissipation quantity and apply integration by parts. This idea was applied in earlier works of Jabin and the second-named author \cite{jabin2018quantitative} on point vortex systems, but we were not clear about how to exploit this dissipation in the Landau setting. For the logarithmic derivative estimates, our preliminary calculations led us to choose the quotient-type auxiliary function motivated by Hamilton \cite{hamilton1993matrix} and Du--Li \cite{du2024collision}.

In the process of this work, we used OpenAI's ChatGPT 6-Astra and 6.1-Sol models to help derive and complete these estimates. The models suggested the anisotropic bounds in Lemma \ref{lem:anisotropic-estimates}, which we used to derive the differential inequalities in Lemma \ref{lem:bernstein-differential-inequality} and Lemma \ref{lem:bernstein-differential-inequality-ii}. They also suggested the idea of splitting configurations according to the empirical moments, as in Definition \ref{def:separation-configurations}, and adding the weight $\eta(v)=\langle v \rangle^{-3}$ in the macroscopic quantities of Definition \ref{def:macroscopic-quantities}. This weight enters the coercivity estimate in Proposition \ref{prop:collision-coercivity}, and the idea of splitting configurations allows us to apply the coercivity estimate in the good region.

We also used these models to help with the proofreading of the manuscript and help editing the language and correcting typos. We take full responsibility for the contents of this manuscript.

\bibliography{ref}
\bibliographystyle{abbrv}

\end{document}